\documentclass[12pt]{amsart}
\usepackage{cases}
\usepackage{amsthm}
\usepackage{amsmath}
\usepackage{amscd}
\usepackage{graphicx}
\usepackage[mathscr]{eucal}
\usepackage{amssymb,mathtools,microtype,booktabs,array,xcolor,tikz}
\usetikzlibrary{arrows.meta}
\definecolor{ink}{HTML}{174D63}
\definecolor{rust}{HTML}{9B452A}
\usepackage[colorlinks,linkcolor=blue,citecolor=blue, pdfstartview=FitH]{hyperref}
\hypersetup{pdfauthor={Qingtao Chen and Shengmao Zhu},
 pdftitle={On the asymptotic expansion of quantum invariants related to surgeries of Whitehead link III: the Reshetikhin-Turaev invariants at the root of unity exp(4 pi sqrt(-1)/r)},
 pdfsubject={Quantum topology and hyperbolic Dehn filling},
 pdfkeywords={Whitehead link, Dehn filling, Turaev-Viro invariants, volume conjecture}}
\usepackage{bookmark}
\numberwithin{equation}{section}
\numberwithin{figure}{section}
\allowdisplaybreaks[2]
\newcommand{\proofheading}[1]{%
  \par\addvspace{\medskipamount}%
  \noindent\textit{#1}\par\nobreak\noindent\ignorespaces}

\newcommand{\C}{\mathbb C}
\newcommand{\Z}{\mathbb Z}
\newcommand{\dd}{\mathop{}\!\mathrm d}
\newcommand{\eps}{\varepsilon}
\newcommand{\cA}{\mathcal A}
\newcommand{\cD}{\mathcal D}

\newcommand{\BW}{\mathcal B}
\newcommand{\Sthree}{S^3}
\DeclareMathOperator{\Vol}{Vol}
\DeclareMathOperator{\TV}{TV}
\DeclareMathOperator{\RT}{RT}
\DeclareMathOperator{\Li}{Li}
\DeclareMathOperator{\re}{Re}
\DeclareMathOperator{\im}{Im}
\DeclareMathOperator{\diag}{diag}
\DeclareMathOperator{\sgn}{sgn}

\DeclareMathOperator{\SO}{SO}
\newcommand{\arx}[1]{\href{https://arxiv.org/abs/#1}{arXiv:#1}}
\DeclareRobustCommand{\TitleRoot}{\ensuremath{e^{\frac{4\pi\sqrt{-1}}{r}}}}

\begin{document}

\title[{\protect\fontsize{8}{10}\protect\selectfont Asymptotic expansions, Reshetikhin--Turaev invariants, Whitehead link surgeries}]{On the asymptotic expansion of quantum invariants related to surgeries of Whitehead link III:\\
the Reshetikhin--Turaev invariants \mbox{at the root of unity \TitleRoot}}

\author{Qingtao Chen}
\address{Department of Applied Mathematics, Xi'an Jiaotong-Liverpool University,\newline
Suzhou, Jiangsu, 215123, China}
\email{\href{mailto:Qingtao.Chen@xjtlu.edu.cn}{Qingtao.Chen@xjtlu.edu.cn}}
\author{Shengmao Zhu}
\address{Department of Mathematics, Zhejiang Normal University,\newline
Jinhua, Zhejiang, 321004, China}
\email{\href{mailto:szhu@zju.edu.cn}{szhu@zju.edu.cn}}
\date{}

\begin{abstract}
Let $M$ be a closed $3$-manifold obtained by rational surgery on both
components of the Whitehead link. For slopes $p_j/q_j$ in the meridian
and preferred longitude marking, assume $(p_j+2q_j)^2+4q_j^2\ge157$
for $j=1,2$. We obtain an asymptotic expansion to all orders as $r$ tends to infinity
through odd integers.
\end{abstract}
\maketitle
\theoremstyle{plain} \newtheorem{thm}{Theorem}[section] \newtheorem{theorem}[%
thm]{Theorem} \newtheorem{lemma}[thm]{Lemma} \newtheorem{corollary}[thm]{%
Corollary} \newtheorem{proposition}[thm]{Proposition} \newtheorem{conjecture}%
[thm]{Conjecture} \theoremstyle{definition}
\newtheorem{remark}[thm]{Remark}
\newtheorem{remarks}[thm]{Remarks} \newtheorem{definition}[thm]{Definition}
\newtheorem{example}[thm]{Example}
\begingroup
\small
\setcounter{tocdepth}{1}
\tableofcontents
\endgroup

\section{Introduction}\label{intro}
In this paper we apply the saddle point method of Chen and Zhu
\cite{CZTwistI,CZTwistII,CZ} to rational surgeries on
both components of the Whitehead link. In the first paper of this
series \cite{CZ}, one cusp was filled and the color of the other
component was prescribed. Here we sum over both colors. The
additional color becomes a third variable of the potential, and
the corresponding critical point equation gives the second Dehn
filling equation.

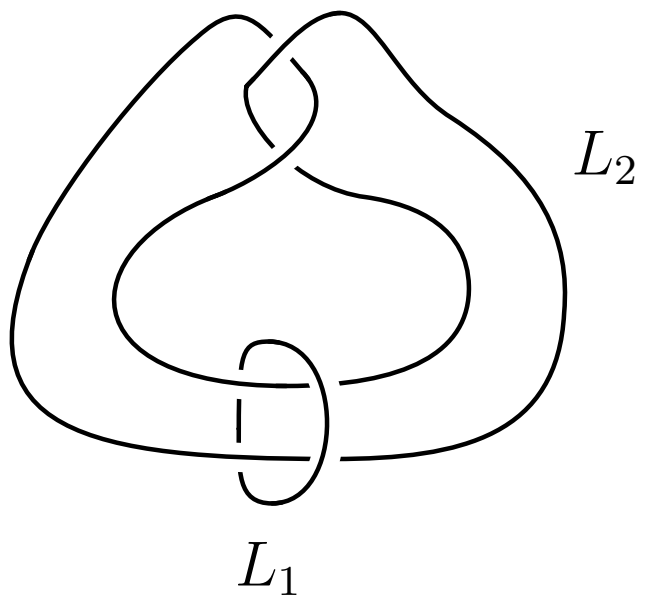
\begin{figure}[ht]
\centering
\begin{tikzpicture}[x=.0105cm,y=-.0105cm,line width=.85pt,
 line join=round,line cap=round,
 over/.style={preaction={draw=white,line width=5.5pt,line cap=butt,shorten >=2pt,shorten <=2pt}}]
 \draw (192,301) .. controls (192,253) and (194,246) .. (211,246)
       .. controls (260,246) and (259,348) .. (213,348)
       .. controls (191,348) and (192,328) .. (192,301);
 \draw (197,85) .. controls (213,69) and (234,39) .. (256,39)
       .. controls (279,39) and (292,84) .. (326,105)
       .. controls (383,142) and (401,181) .. (397,228)
       .. controls (393,305) and (333,320) .. (252,320)
       .. controls (95,320) and (16,303) .. (62,189) % outer arc
       .. controls (78,151) and (131,83) .. (166,54)
       .. controls (194,29) and (204,43) .. (232,76)
       .. controls (261,106) and (212,141) .. (178,154)
       .. controls (87,188) and (84,274) .. (222,274)
       .. controls (297,274) and (338,253) .. (337,211)
       .. controls (336,175) and (306,160) .. (272,155)
       .. controls (230,150) and (191,107) .. (197,85);
 \draw[over] (252,320) .. controls (95,320) and (16,303) .. (62,189);
 \draw[over] (178,154) .. controls (87,188) and (84,274) .. (222,274);
 \draw[over] (197,85) .. controls (213,69) and (234,39) .. (256,39);
 \draw[over] (232,76) .. controls (261,106) and (212,141) .. (178,154);
 \draw[over] (211,246) .. controls (260,246) and (259,348) .. (213,348);
 \node at (211,389) {$L_1$};
 \node at (423,130) {$L_2$};
\end{tikzpicture}
\caption{The Whitehead link $W=L_1\cup L_2$ as in \cite[Figure 1.1]{CZ}.}\label{fig:whitehead}
\end{figure}

Let $W=L_1\cup L_2$ be the Whitehead link in $\Sthree$ shown in
Figure~\ref{fig:whitehead}, and let $E(W)$ be its exterior. We use the
meridians $\mu_j$ and preferred longitudes $\lambda_j$ of
\cite[Remark 1.6, Figure 3.1 and (5.15)--(5.17)]{CZ}. In this convention
$+1$ surgery on $L_1$ gives the figure-eight knot exterior.
Denote by $M=W[p_1/q_1,p_2/q_2]$ the closed $3$-manifold obtained
by filling both boundary tori of $E(W)$ along the slopes
$p_j\mu_j+q_j\lambda_j$, where $\gcd(p_j,q_j)=1$ and $q_j>0$. A
meridional filling on one side leaves the exterior of an unknot and
gives no closed hyperbolic example.

Let $r=2N+1$ with $N\ge1$ and put
\[
 t=e^{\frac{4\pi\sqrt{-1}}r}=e^{\frac{2\pi\sqrt{-1}}{N+\frac12}}.
\]
The volume conjecture \cite{CY} relates the exponential growth of
the quantum invariants of a hyperbolic $3$-manifold to its volume.
We prove the conjecture for the fillings in Theorem~\ref{main}
by computing the asymptotic expansion of $\RT_r(M)$ to all
orders in the normalization of Section~\ref{quantum}.

The cusp modulus in our marking is $2+2\sqrt{-1}$, as we verify in
Section~\ref{gluingeq}. In units of the meridian length the squared
length of the $j$th filling slope is therefore
\[
 D_j=|p_j+(2+2\sqrt{-1})q_j|^2=(p_j+2q_j)^2+4q_j^2 .
\]
The two cusps are interchanged by the symmetry of the Whitehead link
preserving this marking.

\begin{theorem}\label{main}
Suppose that
\begin{equation}\label{length}
 D_j=(p_j+2q_j)^2+4q_j^2\ge157,\qquad j=1,2.
\end{equation}
Then $M=W[p_1/q_1,p_2/q_2]$ is hyperbolic. The potential
$V_{(-1,-1),0}$ has a unique critical point
$P=(a_1,a_2,\theta_2)$ in the region \eqref{geobox} at $\tau=1$.
For any integer $d\ge0$, as $r=2N+1\to\infty$,
\begin{equation}\label{main-exp}
\begin{aligned}
 \RT_r(M)
 &=\xi_r\,\omega\,
   e^{\frac r2 V_{(-1,-1),0}(P)}\\
 &\quad\cdot\left(1+\sum_{n=1}^d\kappa_n
   \left(\frac{4\pi\sqrt{-1}}r\right)^n+O(r^{-d-1})\right).
\end{aligned}
\end{equation}
Here $\xi_r$ has modulus one and is given by \eqref{level-phase}. With
$\mathcal H=V_{(-1,-1),0}''(P)$ and $T=e^{2\pi\sqrt{-1}\theta_2}$,
the leading coefficient is
\[
 \omega=\frac{-8\pi^{3/2}\sqrt{-1}}
 {\sqrt{q_1q_2}\,\sqrt{1-T^2}\,\sqrt{\det(-\mathcal H)}}
 \prod_{j=1}^2\sin\frac{\pi(a_j+d_j)}{q_j}\ne0 .
\]
Lemma~\ref{odd} fixes the integers $d_j$. Section~\ref{final-proof}
specifies the square roots and gives the formulas
\eqref{det-hessian-rat} and \eqref{constant} for the determinant
and the coefficients. Both $\omega$ and $\kappa_n$ are independent
of $r$. Moreover,
$2\pi\re V_{(-1,-1),0}(P)=\Vol(M)$. Consequently
\begin{equation}\label{volumelimit}
\begin{aligned}
 \lim_{\substack{r\to\infty\\r\ \mathrm{odd}}}
       \frac{4\pi}{r}\log|\RT_r(M)|
 &=\Vol(M),\\
 \lim_{\substack{r\to\infty\\r\ \mathrm{odd}}}
       \frac{2\pi}{r}\log|\TV_r(M,t)|
 &=\Vol(M).
\end{aligned}
\end{equation}
\end{theorem}

The expansion holds for fixed slopes along all odd $r$, including
levels with $\gcd(r,q_1q_2)>1$. We have separated the leading
coefficient as in \cite[(1.10)]{CZTwistI} and \cite[(1.7)]{CZTwistIII}.
In the following analogue of \cite[Corollary 1.3]{CZTwistIII}
and \cite[Corollary 1.3]{CZ}, we specify the phase and the lift
of the complex volume.

\begin{corollary}\label{cv-limit}
Under \eqref{length}, let $p'_j=-d_j$ and take the lift
$\mathcal V_*$ in \eqref{lift}. With the logarithm specified below,
\begin{equation}\label{cv-limit-eq}
\begin{aligned}
 &\lim_{\substack{r\to\infty\\r\ {\rm odd}}}\frac{4\pi}{r}
 \log\left[\xi_r^{-1}\,
 e^{\pi\sqrt{-1}\,(N+\frac12)(\frac56+\sum_{j=1}^2\frac{p'_j}{2q_j})}
 \RT_r(M)\right]\\
 &\qquad=\mathcal V_*
 \equiv\Vol(M)+\sqrt{-1}\operatorname{CS}(M)
       \pmod{\pi^2\sqrt{-1}\Z}.
\end{aligned}
\end{equation}
\end{corollary}
\begin{proof}
By \eqref{main-exp} and \eqref{lift}, the quantity inside the
logarithm is $e^{r\mathcal V_* /(4\pi)}\omega(1+O(r^{-1}))$.
We take its logarithm to be
\[
 \frac{r\mathcal V_*}{4\pi}+\log\omega+\log(1+O(r^{-1})),
\]
using a fixed value of $\log\omega$ and the branch vanishing at $1$
for the last term. The limit in \eqref{cv-limit-eq} follows, and
Proposition~\ref{critical-volume} gives the congruence.
\end{proof}

\bigskip
\textbf{Major techniques used in this paper}
Several techniques from earlier papers are adapted here. The overall
program---rewriting a quantum state sum via Poisson summation,
discarding nonleading Fourier modes by contour deformation, and
extracting all-order asymptotics at the geometric saddle
point---follows Ohtsuki's work on the $5_2$ knot \cite{Ohtsuki52},
knots with $6$ crossings \cite{OY6}, hyperbolic knots with $7$
crossings \cite{Ohtsuki7}, and integral surgeries along the
figure-eight knot \cite{Ohtsuki41}. Habiro's formula \cite{Habiro},
normalized as in \cite[(3.19)]{CZ}, writes the colored Whitehead
bracket as a finite sum interpolated by $\varphi_{N,2}$ and
$\lambda_N$ following \cite[(2.10)]{CZTwistII},
\cite[(2.17)--(2.21)]{CZ} and \cite[Section 2.3]{WY}. The surgery
chains are evaluated by continued fractions \cite[(3.13)]{CZ} and
Gaussian reciprocity with quadratic damping (Lemma~\ref{odd}),
avoiding any coprimality condition between $r$ and $q_1q_2$.
Shifted Poisson summation with reversed indices
\cite[(4.26)--(4.29)]{CZ}, dilogarithm bounds via Zagier's
five-term identity \cite{Zagier} around the octahedron point of
\cite[Section 6]{NR}, and the gluing and complex-volume formulas of
\cite{CZ,NCom,NBloch,NZ85,Yoshida85} determine the phase and lift
$\mathcal{V}_*$ in \eqref{lift}. In Section~\ref{local}, the
Poincar\'e--Miranda argument \cite{CZTwistI,CZ} is combined with
degree-five majorant bounds (Lemma~\ref{smallcritical}), a
three-variable Hessian bound extending \cite[(7.17)--(7.21)]{CZ}
(Lemma~\ref{hessian}), contour deformation following
\cite[Section 6.1, Figure 5]{WY} and \cite[(6.41)--(6.42)]{CZ}, and
the expansion conventions of \cite{CZTwistI,CZTwistIII,CZ}.

\bigskip

We outline the proof of Theorem~\ref{main}. In
Section~\ref{computation} we use the continued fractions of the two
surgery coefficients and Habiro's formula for the colored Whitehead
link to express $\RT_r(M)$ as a finite sum. Applying Gaussian
reciprocity to each surgery chain leaves the two colors and the
summation index in Habiro's formula. In Section~\ref{global} we
apply the Poisson summation formula in these three variables and
obtain the Fourier coefficients \eqref{I} with potential \eqref{V}.

In Section~\ref{geom} we express the shapes of the four ideal
tetrahedra in terms of the critical point. The three critical point
equations give the gluing equations and the two logarithmic Dehn
filling equations. We then compute the critical value by integrating
the differential of the Neumann--Zagier potential and including the
contributions of both core geodesics.

In Section~\ref{local} we prove the existence of the critical point
by the Poincar\'e--Miranda theorem and its uniqueness by an estimate
of the Hessian. Deforming the contours shows that only the four
Fourier coefficients with $m=0$ and $\ell_1,\ell_2=\pm1$ contribute
to the expansion. Reflection in the two color variables makes
their contributions equal. The saddle point expansion at one of
these four points gives \eqref{main-exp}, and the real part of the
critical value gives \eqref{volumelimit}.

\bigskip
\textbf{AI disclosure.} The main results of this paper was announced before and authors used AI as an assistant tool in the development of the paper (especially for complete certain computations and detailed analysis). All major techniques used here are employed by previous papers of Chen-Zhu, Wong-Yang and Ohtsuki.

\section{Preliminaries}\label{quantum}
\subsection{The Reshetikhin--Turaev invariant of a closed manifold}
We take $t^\alpha=\exp\bigl(2\pi\sqrt{-1}\,\alpha/(N+\tfrac12)\bigr)$.
As in \cite[Section 2.1]{CZ}, put
\[
 \{j\}=t^{j/2}-t^{-j/2}=2\sqrt{-1}\sin\frac{2\pi j}{r},\quad
 [j]=\frac{\{j\}}{\{1\}},\quad
 \{s\}!=\prod_{j=1}^s\{j\},\quad P_s=|\{s\}!|.
\]
An empty product equals one. In the skein module of the solid torus
let $e_0=1$, $e_1=z$, $e_{n+1}=ze_n-e_{n-1}$, where $z$ is the core.
We use the even labels of the $\SO(3)$ theory \cite{BHMV}. In terms of
the dimension $h$ the Kirby color is
\[
 \Omega_r=\eta_r\!\sum_{\substack{1\le h<r\\h\ {\rm odd}}}[h]e_{h-1},
 \qquad \eta_r=\frac{2\sin(2\pi/r)}{\sqrt r}.
\]
If surgery on an integral framed link $L$ gives $M$, write
$\sigma(L)$ for the signature of its linking matrix and $U_+$ for
the $+1$-framed unknot. With the bracket parameter $e^{\pi\sqrt{-1}/r}$
we have
\begin{equation}\label{closed}
 \RT_r(M)=\eta_r
 \langle\Omega_r,\ldots,\Omega_r\rangle_L\,
 \langle\Omega_r\rangle_{U_+}^{-\sigma(L)}.
\end{equation}
Thus $\RT_r(\Sthree)=\eta_r$. For closed $M$ the relation with the
Turaev--Viro invariant is \cite{DKY,Roberts}
\begin{equation}\label{Z}
 \TV_r(M,t)=|\RT_r(M)|^2 .
\end{equation}

\subsection{Dilogarithm and Lobachevsky functions}\label{interpolation}
On the strip $0<\re z<1$ put
\[
 \lambda(z)=\frac{\Li_2(e^{2\pi\sqrt{-1} z})}{2\pi\sqrt{-1}}
        +\frac{\pi\sqrt{-1}}2\left(z^2-z+\frac16\right).
\]
We continue the dilogarithm from the unit disk with cut $[1,\infty)$.
Differentiating, we obtain $\lambda'(z)=-\log(2\sin\pi z)$, where the
logarithm is real on $(0,1)$. Since $\lambda(1/2)=0$, we have
$\lambda(1-z)=-\lambda(z)$. Write
\[
 D(x,y)=\frac1{2\pi}\im\Li_2(e^{2\pi\sqrt{-1}(x+\sqrt{-1} y)}),\qquad
 \Lambda(x)=D(x,0),\qquad x\in\mathbb{R},\quad y\ge0.
\]
We use the continuous value at integers when $y=0$.
These functions are continuous and one-periodic in $x$.
For real $x\in(0,1)$ we have $\lambda(x)=\Lambda(x)$.
\subsection{Quantum dilogarithm functions}
Let $\gamma$ run from $-\infty$ to $+\infty$ along the real line,
bypassing zero on the upper unit semicircle. Following
\cite[(2.10)]{CZTwistII}, we use the parameter $k\ge2$ in place
of the integer denoted there by $M$. Put
\[
 \begin{aligned}
 t_{N,k}&=\exp\left(\frac{2\pi\sqrt{-1}}{N+1/k}\right),\\
 \varphi_{N,k}(z)&=\int_\gamma
 \frac{e^{(2z-1)u}}{4u\sinh u\,\sinh\bigl(u/(N+1/k)\bigr)}\,\dd u,\\
 \lambda_{N,k}(z)&=
 \frac{\varphi_{N,k}(z)-\varphi_{N,k}(1-z)}{2(N+1/k)}
 \qquad(0<\re z<1).
 \end{aligned}
\]
We use only the case $k=2$. Then $t_{N,2}=e^{4\pi\sqrt{-1}/r}$
and $\varphi_N=\varphi_{N,2}$ is the quantum dilogarithm of
\cite[(2.17)--(2.18)]{CZ}.
The reflection formula \cite[(2.21)]{CZ} gives
\begin{equation}\label{varphireflection}
\begin{aligned}
 \frac{\varphi_N(z)-\varphi_N(1-z)}{2N+1}
 &=\frac{\varphi_N(z)}{N+\frac12}
 +\frac{\pi\sqrt{-1}}2\left(z^2-z+\frac16\right)\\
 &\quad-\frac{\pi\sqrt{-1}}{24(N+\frac12)^2}.
\end{aligned}
\end{equation}
We denote the left hand side of \eqref{varphireflection} by
$\lambda_N(z)=\lambda_{N,2}(z)$. This form gives the real sine
products with their constant factor.
See also \cite[Section 2.3]{WY}.

\begin{lemma}\label{interp}
The function $\lambda_N$ extends to $-\frac1r<\re z<1+\frac1r$ by
\begin{equation}\label{integral}
 \lambda_N(z)=\int_0^\infty
 \left(\frac{\sinh((2z-1)x)}
 {(N+\frac12)\sinh x\,\sinh\bigl(x/(N+\frac12)\bigr)}
                  -\frac{2z-1}{x}\right)\frac{\dd x}{2x}.
\end{equation}
Then $\lambda_N(1-z)=-\lambda_N(z)$ and
\begin{equation}\label{P}
 \begin{aligned}
 P_s&=\sqrt{N+\tfrac12}\,
  \exp\left[-(N+\tfrac12)\lambda_N\left(\frac{s+\frac12}{N+\frac12}\right)\right]
                &&(0\le s\le N),\\
 \lambda_N(z)&=\lambda(z)+O\big((N+\tfrac12)^{-2}\big).
 \end{aligned}
\end{equation}
The last estimate holds with every fixed number of derivatives on compact
subsets of $0<\re z<1$.
\end{lemma}
\begin{proof}
The difference of the integrands for $\varphi_N(z)$ and
$\varphi_N(1-z)$ is even, with principal part $(N+\tfrac12)(2z-1)/(2u^2)$.
The integral of this principal part on $\gamma$ is zero. Subtract it,
straighten the contour and fold the two half-lines. Division by $2N+1$
now gives \eqref{integral}.
The subtraction at zero and exponential decay of the first term at infinity
give local uniform convergence and holomorphy. Reflection is immediate.
On the smaller strip,
\[
 \begin{aligned}
 &(N+\tfrac12)\left[\lambda_N\left(z+\tfrac1r\right)
                         -\lambda_N\left(z-\tfrac1r\right)\right]\\
 &\qquad=\int_0^\infty\left(\frac{\cosh((2z-1)x)}{\sinh x}
                   -\frac1x\right)\frac{\dd x}{x}=:J(z).
 \end{aligned}
\]
Expanding $1/\sinh x$ after differentiation gives
$J'(z)=\sum_{n\ge0}((n+1-z)^{-1}-(n+z)^{-1})=-\pi\cot\pi z$.
For $U(x)=\coth x-1/x$, one has
$1/\sinh x-1/x=U(x/2)-U(x)$. Integrating over a truncated interval and
using $U(0+)=0$, $U(\infty)=1$ gives $J(1/2)=-\log2$.
Consequently $J=\lambda'$. Telescoping at $z=j/(N+\tfrac12)$ yields
\[
 \log P_s=(N+\tfrac12)\left[\lambda_N\left(\tfrac1r\right)
             -\lambda_N\left(\frac{s+\frac12}{N+\frac12}\right)\right].
\]
Substitution $x=(N+\tfrac12)u$ in \eqref{integral} at $z=0$ gives
$\lambda_N(0)=-J(1/2)/r$. Taking $s=N$, using $P_N=\sqrt r$ and
reflecting at $1$ gives
\[
 (N+\tfrac12)\lambda_N(1/r)=\tfrac12\log(N+\tfrac12).
\]
Finally,
\[
 \left|\frac1{(N+\tfrac12)\sinh(x/(N+\tfrac12))}-\frac1x\right|
 \le\frac{Cx}{(N+\tfrac12)^2}\qquad(x>0).
\]
The remaining quotient of
hyperbolic sines is bounded at zero and decays exponentially at infinity on
each compact substrip. The limiting integral has derivative $J$ and vanishes
at $1/2$, so it is $\lambda$. Cauchy's estimates complete the proof.
\end{proof}
\section{Computation of the Reshetikhin--Turaev invariant}\label{computation}
\subsection{Continued fractions}
In this section we compute $\RT_r(M)$ by applying the calculation
in \cite[Section 3]{CZ} successively to the two components of $W$.
In the explicit sum \eqref{half-integer-sum} we write
\[
 (a_1,\ldots,a_k)=(b_{1,1},\ldots,b_{1,l_1}),\qquad
 (b_1,\ldots,b_l)=(b_{2,1},\ldots,b_{2,l_2})
\]
for the continued fraction coefficients of $p_1/q_1$ and $p_2/q_2$,
respectively. We use $h$ for the index $k$ of \eqref{hab} in that
calculation. The three half-integers $m',n',i'$ divided by
$N+\frac12$ give the variables $\theta_1,x,\theta_2$ of \eqref{grid}.

For one slope choose the negative continued fraction
\[
 \frac pq=b_{m+1}-\cfrac1{b_m-\cfrac1{\ddots-\cfrac1{b_1}}}
\]
by the ceiling algorithm. The internal coefficients $b_1,\ldots,b_m$ are at
least two and $b_{m+1}$ is unrestricted. For $q=1$ take $m=0$ and $b_1=p$.
Give the original component framing $b_{m+1}$ and attach a chain
of successive meridians with framings $b_m,\ldots,b_1$, as in
\cite[Figure 3.2]{CZ}. Eliminating the free end replaces each
successive framing by $b_{\nu+1}-1/b_\nu$, with $b_\nu$ understood
as the current framing. This realizes $p/q$ surgery.
For $h_{m+1}=n$ fixed, the chain sum of \cite[(3.13)]{CZ},
including the last twist, takes the form
\begin{equation}\label{kernel}
\begin{split}
 H_{p/q}(n)={}&r^{-(m+1)/2}\!
 \sum_{h_1,\ldots,h_m\bmod r}
 \exp\left(\pi\sqrt{-1}\sum_{\nu=1}^{m+1} b_\nu(h_\nu^2/r+h_\nu)\right)\\
 &\hspace{22mm}\cdot
 \sin\frac{2\pi h_1}{r}\prod_{\nu=1}^m
 \sin\frac{2\pi h_\nu h_{\nu+1}}r .
\end{split}
\end{equation}
If $m=0$, the sum has one term and the first sine is
$\sin(2\pi n/r)$.

Following \cite[Section 3.1]{CZ}, let $C_0=K_0=0$, $C_1=1$ and
\[
 C_{\nu+1}=b_\nu C_\nu-C_{\nu-1},\qquad
 K_\nu=\frac{(-1)^\nu}{C_\nu}\sum_{j=1}^\nu b_jC_j,
 \qquad 1\le\nu\le m .
\]
Then $C_{m+1}=q$ and $b_{m+1}q-C_m=p$. For $s\in\{0,\ldots,q-1\}$,
let $I(s)\in\{0,\ldots,2q-1\}$ and $P(s)\in\Z$ be determined by
\begin{equation}\label{residue-lift}
 I(s)+2qP(s)=-C_m(2s+1+K_m).
\end{equation}
Put
\begin{equation}\label{residue-JK}
\begin{aligned}
 J(s)&=\frac{2s+1}{q}+
       \sum_{\nu=1}^{m}\frac{(-1)^{m+\nu}K_\nu}{C_{\nu+1}},\\
 K(s)&=\frac{C_m}{q}(2s+1+K_m)^2+
       \sum_{\nu=1}^{m-1}\frac{C_\nu K_\nu^2}{C_{\nu+1}} .
\end{aligned}
\end{equation}
In particular, for $q=1$ we have $I(0)=P(0)=K(0)=0$ and $J(0)=1$.
For the two slopes we write $I_j(s_j),P_j(s_j),J_j(s_j),K_j(s_j)$,
$j=1,2$, respectively.

\subsection{Kirby evaluation on the two chains}
Let $b_{j,1},\ldots,b_{j,l_j}$ be the continued fraction coefficients
of $p_j/q_j$, and let $\sigma_j$ be the signature of the corresponding
chain. Since $\operatorname{lk}(L_1,L_2)=0$, the linking matrix is block
diagonal and its signature is $\sigma_1+\sigma_2$. Put
\begin{equation}\label{kirby-phase}
 \begin{aligned}
 \langle\Omega_r\rangle_{U_+}
   &=\exp\left[-\pi\sqrt{-1}\left(\frac3r+\frac{r+1}{4}\right)\right],\\
 \kappa_{j,r}&=\langle\Omega_r\rangle_{U_+}^{-\sigma_j}
   \prod_{\nu=1}^{l_j}(-1)^{b_{j,\nu}}t^{-b_{j,\nu}/4}.
 \end{aligned}
\end{equation}
We compute $\langle\Omega_r\rangle_{U_+}$ after Lemma~\ref{odd}.

\begin{proposition}\label{finite}
For odd $r=2N+1$ the exact closed invariant is
\begin{equation}\label{hab}
\begin{aligned}
 \RT_r(M)&=\frac{\kappa_{1,r}\kappa_{2,r}}{\sqrt{-1}\sqrt r}
 \sum_{k=0}^{N-1}(-1)^kt^{k(k+3)/4}\frac{\{k\}!}{\{2k+1\}!}\\
 &\quad\cdot
 \prod_{j=1}^2\left(\sum_{n=k+1}^{r-1-k}H_{p_j/q_j}(n)
                         \prod_{\nu=-k}^k\{n+\nu\}\right).
\end{aligned}
\end{equation}
\end{proposition}

\begin{proof}
For a chain of length $l$ write $h_l=n$. An encircling color $u$
on a strand of dimension $h$ contributes $(-1)^{u-1}[uh]/[h]$.
For odd dimensions the factors $[h]$ cancel successively, giving
\[
 \prod_{\nu=1}^{l}[h_\nu]\prod_{\nu=1}^{l-1}
       \frac{[h_\nu h_{\nu+1}]}{[h_{\nu+1}]}
 =[h_1]\prod_{\nu=1}^{l-1}[h_\nu h_{\nu+1}].
\]
Apply \eqref{closed} with $h_{j,l_j}=n_j$. Summing over odd
$h_{j,\nu}$ between $1$ and $r-1$ gives
\begin{equation}\label{chain-eval}
\begin{aligned}
 \RT_r(M)
 &=\eta_r^{1+l_1+l_2}\langle\Omega_r\rangle_{U_+}^{-\sigma_1-\sigma_2}
 \sum_{\{h_{j,\nu}\}}\langle e_{n_1-1},e_{n_2-1}\rangle_W\\
 &\quad\cdot\prod_{j=1}^2\left(
  [h_{j,1}]\prod_{\nu=1}^{l_j-1}[h_{j,\nu}h_{j,\nu+1}]
  \prod_{\nu=1}^{l_j} t^{b_{j,\nu}(h_{j,\nu}^2-1)/4}\right).
\end{aligned}
\end{equation}
Habiro's formula \cite{Habiro}, in the convention of \cite[(3.19)]{CZ},
gives for a generic Jones variable
\begin{equation}\label{whitehead-bracket}
\begin{aligned}
 &\langle e_{n_1-1},e_{n_2-1}\rangle_W\\
 &\quad=\frac{(-1)^{n_1+n_2-2}}{\{1\}}
 \sum_{k=0}^{\min(n_1,n_2)-1}(-1)^kt^{k(k+3)/4}
 \frac{\{k\}!}{\{2k+1\}!}\prod_{j=1}^2\prod_{\nu=-k}^k\{n_j+\nu\}.
\end{aligned}
\end{equation}
If $N\le k<\min(n_1,n_2)$, each product over $\nu$ contains a
factor $\{r\}$, whereas the denominator contains only one. These
terms vanish at our root of unity. For $k<N$ a term survives precisely
when $k+1\le n_j\le r-1-k$ for both $j$.

For clarity, keep the second dimension $h$ fixed for one step.
The contribution of the first chain, with its signature correction
and without the outer $\eta_r$ of \eqref{closed}, is
\begin{equation}\label{firstsum}
 \frac{\kappa_{1,r}(-1)^{h-1}}{\{1\}}
 \sum_{k=0}^{N-1}(-1)^kt^{k(k+3)/4}
 \frac{\{k\}!}{\{2k+1\}!}
 \prod_{\nu=-k}^k\{h+\nu\}
 \sum_{n=k+1}^{r-1-k}H_{p_1/q_1}(n)\prod_{\nu=-k}^k\{n+\nu\}.
\end{equation}
Indeed, on the odd dimensions the factor $(-1)^{n-1}$ in
\eqref{whitehead-bracket} is one. Extend each twist from odd dimensions
to all dimensions by
\[
 (-1)^{b(u-1)}t^{b(u^2-1)/4}
 =(-1)^bt^{-b/4}\exp\bigl(\pi\sqrt{-1}\,b(u+u^2/r)\bigr).
\]
This expression is invariant under $u\mapsto r-u$. At each internal
vertex both adjacent sine factors change sign, counting the initial
sine as one of them. At the last vertex the last sine changes sign and
\[
 \prod_{\nu=-k}^k\{r-n+\nu\}=-\prod_{\nu=-k}^k\{n+\nu\}.
\]
Each pair $\{u,r-u\}$ contains one odd integer. Extending the sum at
each vertex to all dimensions thus replaces its factor $\eta_r$ by
$\eta_r/2$. Now $(\eta_r/2)[u]=\sin(2\pi u/r)/\sqrt r$, proving
\eqref{firstsum} by \eqref{kernel}. The product in $h$ vanishes
outside $k+1\le h\le r-1-k$.

In the second chain $h$ is odd, so $(-1)^{h-1}=1$ before the
same reflection. Its contribution for fixed $k$, including the
outer normalization and the denominator $\{1\}$, is
\begin{equation}\label{secondsum}
 \frac{\eta_r}{\{1\}}\,\kappa_{2,r}
   \sum_{h=k+1}^{r-1-k}H_{p_2/q_2}(h)\prod_{\nu=-k}^k\{h+\nu\},
 \qquad \frac{\eta_r}{\{1\}}=\frac1{\sqrt{-1}\sqrt r}.
\end{equation}
Substituting this factor for the part depending on $h$ and the
denominator $\{1\}$ in \eqref{firstsum} proves \eqref{hab}.
\end{proof}

\proofheading{Surgery on the second component with the first color fixed.}
Let $m'_1,\ldots,m'_k$ and $n'_1,\ldots,n'_l$ be
the dimensions on the two chains. Keeping the dimension $m'_k$ fixed as in
\cite[Section 3.2]{CZ}, put
\begin{equation}\label{relative-second}
\begin{aligned}
 &J_{m'_k-1}\left(\mathrm{L5a1}\left[\frac01,\frac{p_2}{q_2}\right];t\right)\\
 &=\frac{(-1)^{m'_k-1}\{1\}}{\{m'_k\}}
   \left(\frac{\sin(2\pi/r)}{\sqrt r}\right)^l
   \sum_{n'_1,\ldots,n'_l=1}^{2N}
   (-1)^{n'_l-1+\sum_{\nu=1}^l b_\nu(n'_\nu-1)}\\
 &\qquad\cdot t^{\sum_{\nu=1}^l b_\nu((n'_\nu)^2-1)/4}
 [n'_1]\prod_{\nu=1}^{l-1}[n'_\nu n'_{\nu+1}]
 \langle e_{m'_k-1},e_{n'_l-1}\rangle_W .
\end{aligned}
\end{equation}
Here $0/1$ denotes the zero framing of the colored component $L_1$.
We perform surgery only on $L_2$ at this step and keep the signature
correction for the closed manifold. By \eqref{whitehead-bracket} and
\eqref{kernel}, we obtain
\begin{align*}
 &J_{m'_k-1}\left(\mathrm{L5a1}\left[\frac01,\frac{p_2}{q_2}\right];t\right)\\
 &=\frac{\prod_{\nu=1}^{l}(-1)^{b_\nu}t^{-b_\nu/4}}{\{m'_k\}}
 \sum_{h=0}^{\min(m'_k,r-m'_k)-1}
 (-1)^ht^{h(h+3)/4}
 \frac{\{m'_k+h\}!\{h\}!}{\{m'_k-h-1\}!\{2h+1\}!}\\
 &\qquad\cdot\sum_{n'_l=h+1}^{2N-h}H_{p_2/q_2}(n'_l)
             \frac{\{n'_l+h\}!}{\{n'_l-h-1\}!}.
\end{align*}
Substituting \eqref{relative-second} in \eqref{chain-eval} and
pairing the dimensions as above, we have
\begin{align*}
 \RT_r(M)
 &=\eta_r\,e^{\sigma(L)(\frac3r+\frac{r+1}4)\pi\sqrt{-1}}
 \left(\frac{\sin(2\pi/r)}{\sqrt r}\right)^k
 \sum_{m'_1,\ldots,m'_k=1}^{2N}
 (-1)^{\sum_{\nu=1}^k a_\nu(m'_\nu-1)}\\
 &\quad\cdot t^{\sum_{\nu=1}^k a_\nu((m'_\nu)^2-1)/4}
 [m'_1]\prod_{\nu=1}^{k-1}[m'_\nu m'_{\nu+1}]
 [m'_k]J_{m'_k-1}\left(\mathrm{L5a1}\left[\frac01,\frac{p_2}{q_2}\right];t\right).
\end{align*}
Each extended color sum contributes $\eta_r/2$. The outer factor
in \eqref{closed} remains $\eta_r$. Using $[m'_k]/\{m'_k\}=1/\{1\}$
and \eqref{kernel} for the first chain gives \eqref{hab}.

\proofheading{The sum over the half-integers.}
As in \cite[(3.27)]{CZ}, let
\[
 m'=N+\tfrac12-m'_k,\qquad n'=N+\tfrac12-n'_l,\qquad
 i'=N-\tfrac12-h .
\]
The range of summation in \eqref{hab} becomes
$|m'|,|n'|\le i'\le N-\frac12$. Since
\[
 H_{p_1/q_1}(r-m'_k)=-H_{p_1/q_1}(m'_k),\qquad
 \prod_{\nu=-h}^h\{r-m'_k+\nu\}=-\prod_{\nu=-h}^h\{m'_k+\nu\},
\]
the terms for $m'$ and $-m'$ are equal. Moreover,
\[
 \frac{(-1)^h}{\sqrt{-1}}t^{h(h+3)/4}
 =\exp\left[\pi\sqrt{-1}\left(\frac{3r}{4}
                   +\frac{(i')^2-i'-2}{r}\right)\right].
\]
Applying \eqref{residue-kernel} below to each of the two chains
in \eqref{hab}, we obtain
\begin{equation}\label{half-integer-sum}
\begin{aligned}
 &\RT_r(M)\\
 &=\frac{2(-1)^{a_k+b_l}}{r^{3/2}\sqrt{q_1q_2}}\,
 e^{\sigma(L)(\frac3r+\frac{r+1}4)\pi\sqrt{-1}}
 \prod_{\nu=1}^k(-1)^{a_\nu}t^{-a_\nu/4}
 \prod_{\nu=1}^l(-1)^{b_\nu}t^{-b_\nu/4}\\
 &\quad\cdot\exp\left[\pi\sqrt{-1}\left(
 \frac{3(k+l-2)}4+\frac{3r}4(1+a_k+b_l)
 -\frac{d_1}{rq_1}-\frac{d_2}{rq_2}\right)\right]\\
 &\quad\cdot\sum_{s_1=0}^{q_1-1}\sum_{s_2=0}^{q_2-1}
 (-1)^{P_1(s_1)+P_2(s_2)}
 e^{-\frac{r\pi\sqrt{-1}}4(K_1(s_1)+K_2(s_2))}\\
 &\quad\cdot\sum_{m'=\frac12}^{N-\frac12}
 \sum_{n'=-N+\frac12}^{N-\frac12}
 \sum_{i'=\max\{m',|n'|\}}^{N-\frac12}
 \sin\left(\frac{\pi m'}{(N+\frac12)q_1}-\pi J_1(s_1)\right)\\
 &\quad\cdot\sin\left(\frac{\pi n'}{(N+\frac12)q_2}-\pi J_2(s_2)\right)
 e^{-\pi\sqrt{-1}\left(\frac{I_1(s_1)m'}{q_1}
                       +\frac{I_2(s_2)n'}{q_2}\right)}\\
 &\quad\cdot\exp\left[\frac{\pi\sqrt{-1}}r\left(
 \frac{p_1(m')^2}{q_1}+\frac{p_2(n')^2}{q_2}+(i')^2-i'-2\right)\right]\\
 &\quad\cdot
 \frac{\{2N-m'-i'\}!\{2N-n'-i'\}!\{N-i'-\frac12\}!}
      {\{i'-m'\}!\{i'-n'\}!\{2N-2i'\}!}.
\end{aligned}
\end{equation}
All three half-integer sums have step one. For the Poisson summation
formula we use the full range $-N+\frac12\le m'\le N-\frac12$,
replace the lower bound for $i'$ by $\max\{|m'|,|n'|\}$, and omit
the factor $2$ in \eqref{half-integer-sum}.

\subsection{Odd indices and reciprocity}
For an odd integer $\ell$ and an integer $d$ with $pd\equiv-1\bmod q$,
put
\begin{equation}\label{cs}
 c_\ell=\exp\left(\pi\sqrt{-1}\,(N+\tfrac12)
                 \left(\ell-\frac{d\ell^2}{2q}\right)\right).
\end{equation}
We fix the integer $d$ by the continued fraction in the next lemma.
Then $p'=-d$, $q'=(1+pd)/q$ satisfy $pp'+qq'=1$.

\begin{lemma}\label{odd}
For $q=1$ take $d=0$. Otherwise let $B$ be the $m$-by-$m$ internal chain
matrix with diagonal $b_1,\ldots,b_m$ and adjacent entries $-1$, and put
$d=q(B^{-1})_{11}$. If $n=(N+\frac12)(1-a)$ is an integer, then
\begin{equation}\label{oddK}
\begin{aligned}
 e^{\pi\sqrt{-1}\,(N+\frac12)a}H_{p/q}(n)
 &= C_r\!\sum_{\substack{\ell\bmod 2q\\ \ell\ {\rm odd}}}
     c_\ell\sin\frac{\pi(a-d\ell)}q\\
 &\quad\cdot\exp\left[\pi\sqrt{-1}\,(N+\tfrac12)
              \left(\frac{pa^2}{2q}+\frac{\ell a}{q}\right)\right],
\end{aligned}
\end{equation}
where $C_r$ is given by \eqref{exact-cr} and $|C_r|=1/\sqrt{rq}$.
Moreover,
\begin{equation}\label{oddSigns}
 c_{\ell+2q}=c_{-\ell}=-c_\ell,\qquad
 \sin\frac{\pi(-a+d\ell)}q=-\sin\frac{\pi(a-d\ell)}q .
\end{equation}
\end{lemma}

\begin{proof}
For $q=1$ take $\ell=1$ in \eqref{oddK}. Use
$e^{-2\pi\sqrt{-1}\,p(N+\frac12)a}=(-1)^p$ and
$\sin(\pi(1-a))=\sin(\pi a)$ in \eqref{kernel}.

For $q>1$ the leading principal minors of $B$ start with $1,b_1$,
and each subsequent minor is $b_j$ times the preceding one minus
the one before it. Hence they are positive and the continued
fraction gives
\[
 \det B=q,\qquad b_{m+1}-(B^{-1})_{mm}=p/q,\qquad (B^{-1})_{1m}=1/q .
\]
The identity for complementary minors gives
$d\,q(B^{-1})_{mm}\equiv1\bmod q$ (for $m=1$ both factors are one).
Thus $pd\equiv-1\bmod q$. Let $e_j$ be the $j$th coordinate vector
of $\Z^m$. The last coordinate of $B^{-1}e_1$ is $1/q$, so $e_1$
generates $\Z^m/B\Z^m$.

Expand the $m$ edge sines in \eqref{kernel}. Reversing the signs of
$h_1,\ldots,h_j$ reverses the $j$th edge exponential and the initial sine,
leaving the other edge exponentials unchanged. Thus \emph{under the sum}
each edge sine can be replaced by $\sqrt{-1}\exp(-2\pi\sqrt{-1} h_jh_{j+1}/r)$.
Expand the initial sine with sign $\epsilon=\pm1$. With
$\mathbf1=(1,\ldots,1)^T$ and
$v=(N+\tfrac12)(B\mathbf1+e_1+e_m)-ne_m+\epsilon e_1$, the internal
Gaussian sum is
\begin{equation}\label{recip}
 \sum_{h\bmod r}e^{\pi\sqrt{-1}(h^TBh+2v^Th)/r}
 =\frac{r^{m/2}e^{\pi\sqrt{-1} m/4}}{\sqrt q}
 \sum_{j\bmod q}e^{-\pi\sqrt{-1}(v+rj e_1)^TB^{-1}(v+rj e_1)/r}.
\end{equation}
Here $B\mathbf1+e_1+e_m\equiv\diag B\bmod 2$, so the linear signs
match those of \eqref{kernel}. Vector congruences are componentwise.

We include the reciprocity argument to cover levels sharing factors with
$q$. In the sum over $h\in\Z^m$ insert the damping factor
$\exp(-\pi\delta h^TBh/r)$ and multiply by $\delta^{m/2}$.
The congruence $2v\equiv r\diag B\bmod2$ makes the phase periodic modulo
$r\Z^m$, so the limit as $\delta\to0^+$ is the left side of
\eqref{recip} times $r^{-m/2}/\sqrt q$. Poisson summation before taking the
limit gives
\[
 \frac{\delta^{m/2}}{\sqrt q}
 \left(\frac r{\delta-\sqrt{-1}}\right)^{m/2}
 \sum_{k\in\Z^m}
 \exp\left(-\frac{\pi(v+rk)^TB^{-1}(v+rk)}{r(\delta-\sqrt{-1})}\right).
\]
The same parity congruence makes the limiting phase periodic modulo $B\Z^m$.
In each coset $k=je_1+Bh$ the rescaling $\sqrt\delta h$ gives a Gaussian
Riemann sum with integral $r^{-m/2}/\sqrt q$. Indeed
$(\delta-\sqrt{-1})^{-1}=\sqrt{-1}+\delta+O(\delta^2)$, with vanishing scaled remainder
on bounded sets and an integrable Gaussian tail. Cancelling the common
factor proves \eqref{recip}.

Set $\ell=-(2j+1)$. Since $n=(N+\tfrac12)(1-a)$, we have
\[
 v+rje_1=(N+\tfrac12)(B\mathbf1-\ell e_1+a e_m)+\epsilon e_1.
\]
Using $(B\mathbf1)^TB^{-1}e_j=1$ for $j=1,m$, we obtain
\begin{align*}
 &(B\mathbf1-\ell e_1+a e_m)^TB^{-1}(B\mathbf1-\ell e_1+a e_m)\\
 &\qquad=\mathbf1^TB\mathbf1-2\ell+2a+\frac{d\ell^2-2\ell a}q
                  +(B^{-1})_{mm}a^2,\\
 &\sum_{\epsilon=\pm1}\frac{\epsilon}{2\sqrt{-1}}\,
   e^{-\pi\sqrt{-1}\,\epsilon(1+(a-d\ell)/q)}
     =\sin\frac{\pi(a-d\ell)}q .
\end{align*}
The term in $\epsilon^2$ gives $e^{-\pi\sqrt{-1}\,d/(rq)}$.
Combining the $m$ edge factors with \eqref{recip} gives
\[
 (\sqrt{-1})^m e^{\pi\sqrt{-1}\,m/4}=e^{3\pi\sqrt{-1}\,m/4}.
\]
For $b=b_{m+1}$ the last twist is
\[
 e^{\pi\sqrt{-1}\, b(n+n^2/r)}
 =(-1)^b\exp\left[\pi\sqrt{-1}\,(N+\tfrac12)b(3+a^2)/2\right].
\]
Using $b-(B^{-1})_{mm}=p/q$ proves \eqref{oddK}, with
\begin{equation}\label{exact-cr}
 C_r=
 \begin{cases}
 \dfrac{(-1)^p}{\sqrt r}\,
 e^{\pi\sqrt{-1}\,(N+\frac12)(3p/2-1)},&q=1,\\[2mm]
 \dfrac{(-1)^b}{\sqrt{rq}}\exp\!\left[\pi\sqrt{-1}
 \left(\dfrac{3m}4-\dfrac{d}{rq}
 +\dfrac r4(3b-\mathbf1^TB\mathbf1)\right)\right],&q>1 .
 \end{cases}
\end{equation}
For $q=1$ the factor $e^{-\pi\sqrt{-1}\,(N+\frac12)}$ in $C_r$
cancels $c_1=e^{\pi\sqrt{-1}\,(N+\frac12)}$ from the sole residue.
In both cases $|C_r|=r^{-(m+1)/2}r^{m/2}/\sqrt q$.
Finally,
\[
 \frac{c_{\ell+2q}}{c_\ell}=(-1)^{q-d(\ell+q)}=-1,\qquad
 \frac{c_{-\ell}}{c_\ell}=e^{-2\pi\sqrt{-1}\,(N+\frac12)\ell}=-1,
\]
since $d$ is odd if $q$ is even. Under $\ell\mapsto\ell+2q$
the sine is unchanged and the last exponential in \eqref{oddK}
acquires the factor $e^{2\pi\sqrt{-1}\,(N+\frac12)a}=-1$.
This proves independence of the representatives.
\end{proof}

For the $j$th surgery we write $d_j,C_{r,j},c_{j,\ell}$ for
$d,C_r,c_\ell$ in Lemma~\ref{odd}.

\proofheading{The continued fraction form of the chain sum.}
We now prove the formula used in \eqref{half-integer-sum}. For
$b=b_{m+1}$ and $n=(N+\frac12)(1-a)$, we claim that
\begin{equation}\label{residue-kernel}
\begin{aligned}
 H_{p/q}(n)
 &=\frac{(-1)^{b+1}}{\sqrt{rq}}
 \exp\left[\pi\sqrt{-1}\left(\frac{3m}4-\frac{d}{rq}
                                  +\frac{3rb}4\right)\right]\\
 &\quad\cdot\sum_{s=0}^{q-1}(-1)^{P(s)}
 \sin\left(\frac{\pi a}{q}-\pi J(s)\right)\\
 &\quad\cdot\exp\left[\pi\sqrt{-1}\,(N+\tfrac12)
 \left(\frac{pa^2}{2q}-\frac{I(s)a}{q}-\frac{K(s)}2\right)\right].
\end{aligned}
\end{equation}
For $q=1$ this follows from \eqref{kernel} and
$\sin(\pi a-\pi)=-\sin(\pi a)$. Suppose $q>1$. Put
\[
 w=(-1)^m(b_1,\ldots,b_m)^T+(2s+1)e_m,\qquad
 \ell=q-I(s)-2qP(s).
\]
Eliminating the first $m-1$ variables in $B$ gives the successive
pivots $C_{\nu+1}/C_\nu$. The $\nu$th entry of the transformed
right hand side is
\[
 \frac{(-1)^m}{C_\nu}\sum_{j=1}^{\nu} b_jC_j
       +(2s+1)\delta_{\nu m}
 =(-1)^{m+\nu}K_\nu+(2s+1)\delta_{\nu m}.
\]
Back substitution and completion of squares give
\begin{align*}
 (B^{-1}w)_1&=\sum_{\nu=1}^m
 \frac{(-1)^{m+\nu}K_\nu+(2s+1)\delta_{\nu m}}{C_{\nu+1}}=J(s),\\
 q(B^{-1}w)_m&=C_m(2s+1+K_m)=\ell-q,\\
 w^TB^{-1}w&=\sum_{\nu=1}^m\frac{C_\nu}{C_{\nu+1}}
 \left((-1)^{m+\nu}K_\nu+(2s+1)\delta_{\nu m}\right)^2=K(s)
\end{align*}
by \eqref{residue-lift} and \eqref{residue-JK}.
Since $(B^{-1})_{m1}=1/q$, the last entry of $B^{-1}(w-\ell e_1)$
is $-1$. Back substitution in rows $m,\ldots,2$ gives odd integers
in all the other entries, and the first row shows that $\ell$ is odd.
Thus, for some $h\in\Z^m$ with $h_m=0$,
\[
 w=-B\mathbf1+\ell e_1+2Bh .
\]
It follows that
\begin{align*}
 J(s)&=-1+\frac{d\ell}{q}+2h_1,\\
 K(s)&=\mathbf1^TB\mathbf1-2\ell+\frac{d\ell^2}{q}
       +4h^T(Bh-B\mathbf1+\ell e_1).
\end{align*}
The last term is divisible by $8$, since
$h^T(Bh-B\mathbf1+\ell e_1)\equiv h_m\equiv0\pmod 2$.
As $\gcd(C_m,q)=1$, the $q$ values of $\ell$ give all the odd
classes modulo $2q$. Taking $q-I(s)=\ell+2qP(s)$ as representative
in \eqref{oddK}, we obtain from \eqref{cs} and \eqref{oddSigns}
\begin{align*}
 e^{-\frac{r\pi\sqrt{-1}}4\mathbf1^TB\mathbf1}c_{q-I(s)}
 &=(-1)^{P(s)}e^{-\frac{r\pi\sqrt{-1}}4K(s)},\\
 \sin\frac{\pi(a-d(q-I(s)))}q
 &=-\sin\left(\frac{\pi a}{q}-\pi J(s)\right).
\end{align*}
Substituting these two identities and \eqref{exact-cr} in
\eqref{oddK} proves \eqref{residue-kernel}.

Since $m',n'\in\Z+\frac12$, the two signs in
\eqref{half-integer-sum} can also be read off directly.
\begin{align*}
 e^{-\pi\sqrt{-1}(I_1(s_1)+2q_1P_1(s_1))m'/q_1}
 &=(-1)^{P_1(s_1)}e^{-\pi\sqrt{-1}I_1(s_1)m'/q_1},\\
 e^{-\pi\sqrt{-1}(I_2(s_2)+2q_2P_2(s_2))n'/q_2}
 &=(-1)^{P_2(s_2)}e^{-\pi\sqrt{-1}I_2(s_2)n'/q_2}.
\end{align*}
Allowing all representatives of the two odd classes gives
\[
 \ell_j=2q_jm_j-q_j-I_j(s_j),\qquad
 0\le s_j<q_j,\quad m_j\in\Z,\quad j=1,2 .
\]
This parametrization is one-to-one also when $q_j=1$.

\begin{proof}[Evaluation of the Kirby factor in \eqref{kirby-phase}]
The one-dimensional case of \eqref{recip} with
$B=(1)$ and $v=N+\tfrac12$ gives
\[
 G_r=\sum_{h\bmod r}e^{\pi\sqrt{-1}(h+h^2/r)}
      =\sqrt r\,e^{\pi\sqrt{-1}(1-r)/4}.
\]
Expanding $\sin^2(2\pi h/r)$ and shifting $h$ by $\pm2$ gives
\[
 \sum_{h\bmod r}e^{\pi\sqrt{-1}(h+h^2/r)}\sin^2(2\pi h/r)
       =\tfrac12(1-e^{-4\pi\sqrt{-1}/r})G_r.
\]
Pairing $h$ with $r-h$ in the $+1$-framed unknot gives
\begin{align*}
 \langle\Omega_r\rangle_{U_+}
 &=\eta_r\!\!\sum_{\substack{1\le h<r\\h\ {\rm odd}}}
           [h]^2t^{(h^2-1)/4}\\
 &= -\frac{\eta_r e^{-\pi\sqrt{-1}/r}}{4\sin^2(2\pi/r)}
                  (1-e^{-4\pi\sqrt{-1}/r})G_r\\
 &= -\frac{\sqrt{-1}\,e^{-3\pi\sqrt{-1}/r}}{\sqrt r}G_r
  =e^{-\pi\sqrt{-1}(3/r+(r+1)/4)}.
\end{align*}
\end{proof}

\subsection{The summation variables}
In \eqref{hab} denote the two dimensions by $n_1,n_2$. Following
\cite[(3.27), (3.48) and Section 7]{CZ}, set
\begin{equation}\label{grid}
 \theta_1=1-\frac{n_1}{N+\frac12},\qquad
 x=1-\frac{n_2}{N+\frac12},\qquad
 \theta_2=1-\frac{k+1}{N+\frac12}.
\end{equation}
Write $(a_1,a_2)=(\theta_1,x)$ when the two colors enter symmetrically.
All three coordinates multiplied by $N+\tfrac12$ belong to
$\Z+\tfrac12$, and $0<\theta_2<1$, $|\theta_1|,|x|\le\theta_2$.

The equality $P_sP_{r-1-s}=r$ follows from the primitivity of $t$.
For $a=1-n/(N+\frac12)$, it gives
\begin{equation}\label{factor}
 \begin{aligned}
 \left|\prod_{\nu=-k}^k\{n+\nu\}\right|
 &=\frac{P_{n+k}}{P_{n-k-1}}
   =\frac{r}{P_{(N+\frac12)(\theta_2+a)}P_{(N+\frac12)(\theta_2-a)}},\\
 \frac{P_k}{P_{2k+1}}&=\frac{P_kP_{r\theta_2}}r .
 \end{aligned}
\end{equation}
When $\theta_2<1/2$, we have $|(N+\tfrac12)a|\le
(N+\tfrac12)\theta_2\le k+\tfrac12$. Exactly $n+k-N$ sine factors
are negative. Consequently
\begin{equation}\label{Fsign}
 \prod_{\nu=-k}^k\{n+\nu\}
 =(\sqrt{-1})^{2k+1}(-1)^{n+k-N}\frac{P_{n+k}}{P_{n-k-1}}
 =e^{\pi\sqrt{-1}\,(N+\frac12)a}\frac{P_{n+k}}{P_{n-k-1}} .
\end{equation}
Only the absolute values in \eqref{factor} will be used for $\theta_2\ge1/2$.

For the two colors use the multiset
\[
 \cA=\cA(\theta_1,x,\theta_2)=
 \{\theta_2,\theta_2+\theta_1,\theta_2-\theta_1,\theta_2+x,\theta_2-x\}
\]
and define
\[
 S(\theta_1,x,\theta_2;y)=\sum_{z\in\cA}D(z,y)-D(2\theta_2,2y)
\]
for real $\theta_1,x,\theta_2$. Uniformly for $0\le s\le r-1$,
\[
 \log P_s=-(N+\tfrac12)\Lambda\left(\frac{s}{N+\frac12}\right)+O(\log N).
\]
Indeed, compare the Riemann sum for $\log|2\sin\pi x|$ with its integral
on each interval of monotonicity. Near a singularity the adjacent cells
cost $O(\log N)$ after multiplication by $N+\tfrac12$, since every
nonsingular grid point has distance at least $1/r$ from the nearest
integer. Shifts by $O(1/N)$ have the same cost.
By \eqref{factor}, each term of \eqref{hab} indexed by $(k,n_1,n_2)$
is therefore bounded by
\begin{equation}\label{rough}
 CN^{A}\exp\bigl\{(N+\tfrac12)S(\theta_1,x,\theta_2;0)\bigr\},
\end{equation}
where \(C\) and \(A\) are positive constants independent of \(N\) and the summation indices.

\subsection{The potential function for two rational surgeries}
Put $\cD=\{(\theta_1,x,\theta_2)\in\mathbb{R}^3:0<\theta_2<1/2,\ |\theta_1|,|x|<\theta_2\}$ and define
\begin{equation}\label{G}
\begin{aligned}
 G(\theta_1,x,\theta_2)
 &=\pi\sqrt{-1}(\theta_1^2+x^2+\theta_2^2-\theta_2)\\
 &\quad+\frac{1}{2\pi\sqrt{-1}}\Big[
 \Li_2(e^{2\pi\sqrt{-1}\theta_2})-\Li_2(e^{4\pi\sqrt{-1}\theta_2})\\
 &\qquad +\Li_2(e^{2\pi\sqrt{-1}(\theta_2+\theta_1)})
 +\Li_2(e^{2\pi\sqrt{-1}(\theta_2-\theta_1)})\\
 &\qquad +\Li_2(e^{2\pi\sqrt{-1}(\theta_2+x)})
 +\Li_2(e^{2\pi\sqrt{-1}(\theta_2-x)})\Big],
\end{aligned}
\end{equation}
\begin{equation}\label{V}
\begin{aligned}
 V_{\ell,m}(\theta_1,x,\theta_2)
 &=G(\theta_1,x,\theta_2)-2\pi\sqrt{-1}\,m\theta_2\\
 &\quad+\pi\sqrt{-1}\left(\frac{p_1\theta_1^2}{2q_1}+\frac{\ell_1\theta_1}{q_1}
             +\frac{p_2x^2}{2q_2}+\frac{\ell_2x}{q_2}\right).
\end{aligned}
\end{equation}
Here $\ell\in(2\Z+1)^2$ and from now on $m\in\Z$ denotes the internal
frequency. We also use \eqref{V} for real $\ell$ in the construction
of the critical point in Section~\ref{saddle}. On the tube over $\cD$,
the six arguments $\theta_2,2\theta_2,\theta_2\pm\theta_1,\theta_2\pm x$
in the exponents of \eqref{G} have real parts in $(0,1)$.

We compare \eqref{V} with the potential $V^\pm$ in \cite[(5.6)]{CZ}.
For $\ell_1=\mp1$ and $p'_1=-d_1$, subtraction gives
\begin{equation}\label{one-cusp-phase}
\begin{aligned}
 &V_{(\mp1,\ell_2),m}(\theta_1,x,\theta_2)
       -V^\pm(p_1,q_1;\theta_1,\theta_2)\\
 &\quad=\pi\sqrt{-1}\left[\left(1+\frac{p_2}{2q_2}\right)x^2
       +\frac{\ell_2x}{q_2}-2m\theta_2-\frac56-\frac{p'_1}{2q_1}\right]\\
 &\qquad+\frac{1}{2\pi\sqrt{-1}}\Big[
       \Li_2(e^{2\pi\sqrt{-1}(\theta_2+x)})
      +\Li_2(e^{2\pi\sqrt{-1}(\theta_2-x)})
      -2\Li_2(e^{2\pi\sqrt{-1}\theta_2})\Big].
\end{aligned}
\end{equation}
At $x=0$ and $m=0$ only the constant
$-\pi\sqrt{-1}(5/6+p'_1/(2q_1))$ remains. For arbitrary $x$, the
last line is even in $x$. The two linear color terms in \eqref{V}
come from the two copies of \eqref{oddK}. We now derive the other
terms, including the constant phase, directly from \eqref{hab}.

We now write the four potentials in the form of \cite[(5.6)]{CZ}.
For this calculation put
\[
 (x,y,z)=(a_1,a_2,\theta_2)
 =\left(\frac{m'}{N+\frac12},\frac{n'}{N+\frac12},
                              \frac{i'}{N+\frac12}\right)
\]
on the lattice \eqref{grid}. For $\epsilon_1,\epsilon_2\in\{1,-1\}$
chosen independently, take
\[
 I_j(s_j^{\epsilon_j})=\epsilon_j-q_j+2m_j^{\epsilon_j}q_j .
\]
Then $\ell_j=-\epsilon_j$, and
\[
 2m_j^{\epsilon_j}-\frac{I_j(s_j^{\epsilon_j})}{q_j}
       =1-\frac{\epsilon_j}{q_j}.
\]
Before applying the dilogarithm reflection formula, the linear term
in $z$ is $-2\pi\sqrt{-1}\,z$. As in \cite[(5.4)--(5.6)]{CZ},
we include the Fourier term $2\pi\sqrt{-1}\,z$ in the potential.
The corresponding sign on the lattice is
$e^{2\pi\sqrt{-1}\,(N+\frac12)z}=-1$.
Adding the constant
\[
 \pi\sqrt{-1}\left(\frac{K_1(s_1^{\epsilon_1})}{2}+\frac{p'_1}{2q_1}
                 +\frac{K_2(s_2^{\epsilon_2})}{2}+\frac{p'_2}{2q_2}\right)
\]
cancels the two terms $-\pi\sqrt{-1}\,K_j(s_j^{\epsilon_j})/2$
in the exponents of \eqref{residue-kernel} after division by
$N+\frac12$. Thus we have
\begin{equation}\label{four-potentials}
\begin{aligned}
 &\widehat V^{\epsilon_1,\epsilon_2}(x,y,z)\\
 &=\pi\sqrt{-1}\left[\frac12+\frac{p'_1}{2q_1}+\frac{p'_2}{2q_2}
 +\left(1-\frac{\epsilon_1}{q_1}\right)x
 +\left(1-\frac{\epsilon_2}{q_2}\right)y\right.\\
 &\hspace{35mm}\left.{}-2xz-2yz+2z^2
                  +\frac{p_1}{2q_1}x^2+\frac{p_2}{2q_2}y^2\right]\\
 &\quad+\frac{1}{2\pi\sqrt{-1}}\Big[
 -\Li_2(e^{-2\pi\sqrt{-1}(x+z)})+\Li_2(e^{2\pi\sqrt{-1}(z-x)})\\
 &\hspace{37mm}{}-\Li_2(e^{-2\pi\sqrt{-1}(y+z)})
                      +\Li_2(e^{2\pi\sqrt{-1}(z-y)})\\
 &\hspace{37mm}{}-\Li_2(e^{-2\pi\sqrt{-1}z})
                      +\Li_2(e^{-4\pi\sqrt{-1}z})\Big].
\end{aligned}
\end{equation}
Indeed, for $u=x+z,y+z,z,2z$, Section~\ref{interpolation} gives
\[
 \frac{-\Li_2(e^{-2\pi\sqrt{-1}u})}{2\pi\sqrt{-1}}
 =\frac{\Li_2(e^{2\pi\sqrt{-1}u})}{2\pi\sqrt{-1}}
       +\pi\sqrt{-1}\left(u^2-u+\frac16\right).
\]
Substituting in \eqref{four-potentials} and using \eqref{G} and
\eqref{V}, we obtain
\[
 \widehat V^{\epsilon_1,\epsilon_2}(x,y,z)
 =V_{(-\epsilon_1,-\epsilon_2),0}(x,y,z)
   +\pi\sqrt{-1}\left(\frac56+\frac{p'_1}{2q_1}+\frac{p'_2}{2q_2}\right).
\]
In particular, $2\pi\widehat V^{+,+}(P)=\mathcal V_*$ in \eqref{lift}.

\subsection{The amplitude on the half-integer lattice}

On a compact subset of $\cD$, for all sufficiently large $N$,
the indices on the right of \eqref{factor} are at most $N$.
Since $\lambda_N(1-z)=-\lambda_N(z)$ and
$(k+\frac12)/(N+\frac12)=1-\theta_2-1/r$, \eqref{P} gives
\begin{equation}\label{absprod}
 \begin{aligned}
 &\frac{P_k}{P_{2k+1}}\prod_{j=1}^2\frac{P_{n_j+k}}{P_{n_j-k-1}}
 =\frac{rP_kP_{r\theta_2}}
       {\prod_{j=1}^2 P_{n_j-k-1}P_{r-1-n_j-k}}\\
 &\quad=2\exp\left\{(N+\tfrac12)\left[
    \sum_{z\in\cA}\lambda_N\left(z+\tfrac1r\right)
       -\lambda_N\left(2\theta_2+\tfrac1r\right)\right]\right\}.
 \end{aligned}
\end{equation}
The factor $2$ is $r/(N+\frac12)$.

The phase of the signed factorial quotient, on $\theta_2<1/2$, is
\begin{align*}
 &(-1)^k t^{k(k+3)/4}\,\frac{\{k\}!/\{2k+1\}!}{P_k/P_{2k+1}}\\
 &\quad=(-1)^{3k+1-N}(\sqrt{-1})^{-k-1}e^{\pi\sqrt{-1}\,k(k+3)/r}\\
 &\quad=\exp\left[\pi\sqrt{-1}\left(1-\frac1{N+\frac12}
    +(N+\tfrac12)\frac{\theta_2^2-3\theta_2}{2}
                          -\frac{\theta_2}2\right)\right]\\
 &\quad=\exp\left[\pi\sqrt{-1}\left(-\frac1{N+\frac12}
    +(N+\tfrac12)\frac{\theta_2^2+\theta_2}{2}
                          -\frac{\theta_2}2\right)\right].
\end{align*}
The last equality uses $e^{-2\pi\sqrt{-1}\,(N+\frac12)\theta_2}=-1$.
The quadratic terms in \eqref{varphireflection} give
\begin{align*}
 &\sum_{z\in\cA}\left(z^2-z+\frac16\right)
       -\left(4\theta_2^2-2\theta_2+\frac16\right)\\
 &\qquad=\theta_2^2-3\theta_2+2\theta_1^2+2x^2+\frac23 .
\end{align*}
Adding half of this polynomial to the $\theta_2$ polynomial
in the phase gives
\[
 \theta_1^2+x^2+\theta_2^2-\theta_2+\tfrac13 .
\]
Combining \eqref{Fsign}, \eqref{oddK} and \eqref{absprod}, we obtain
the following expression for the summand of \eqref{hab} before the
outer factor $\kappa_{1,r}\kappa_{2,r}/(\sqrt{-1}\sqrt r)$,
\begin{equation}\label{exact-grid}
\begin{aligned}
 &2e^{\pi\sqrt{-1}\left(\frac{N+\frac12}{3}-\frac1{N+\frac12}\right)}
 C_{r,1}C_{r,2}\,A_N(\theta_1,x,\theta_2)\\
 &\quad\cdot\sum_{\substack{\ell_j\bmod 2q_j\\ \ell_j\ {\rm odd}}}
   e^{(N+\frac12)V_{\ell,0}}
   \prod_{j=1}^2c_{j,\ell_j}\sin\frac{\pi(a_j-d_j\ell_j)}{q_j}.
\end{aligned}
\end{equation}
Here the amplitude is given by
\begin{equation}\label{amp}
\begin{aligned}
 \log A_N
 &=-\frac{\pi\sqrt{-1}\,\theta_2}2
 +(N+\tfrac12)\sum_{z\in\cA}
 \left[\lambda_N\left(z+\tfrac1r\right)-\lambda(z)\right]\\
 &\quad-(N+\tfrac12)\left[\lambda_N\left(2\theta_2+\tfrac1r\right)
                                     -\lambda(2\theta_2)\right].
\end{aligned}
\end{equation}
By Lemma~\ref{interp}, $A_N=A_\infty(1+O(N^{-1}))$ with derivatives
on compact subsets of the tube, where
\begin{equation}\label{ampinf}
 A_\infty=\exp\left[-\frac{\pi\sqrt{-1}\,\theta_2}{2}
 +\frac12\left(\sum_{z\in\cA}\lambda'(z)-\lambda'(2\theta_2)\right)\right].
\end{equation}
Both amplitudes are even in each color and $A_\infty$ never vanishes.

\section{Poisson summation formula}\label{global}
As in \cite[Section 4]{CZ}, we first estimate the summands outside
a compact subset of $\cD$. We then apply the Poisson summation
formula to the remaining sum. There are now two independent
surgery residues and three half-integer summation variables.

Put
\begin{gather*}
 \theta_{2,*}=\frac{\arctan 2}{2\pi},\qquad h=\frac{\log 5}{4\pi},
 \qquad u_*=\theta_{2,*}+\sqrt{-1} h,\\
 T_*=e^{2\pi\sqrt{-1} u_*}=\frac{1+2\sqrt{-1}}{5},\qquad P_*=(0,0,u_*).
\end{gather*}
Retain the convex polytope
\[
 Q=\{(\theta_1,x,\theta_2)\in\mathbb{R}^3:0.092\le \theta_2\le0.266,\ |\theta_1|,|x|\le \theta_2-0.034\}.
\]
We first obtain bounds for the classical phases. These bounds will determine
a single cutoff for all the Fourier coefficients.

\begin{proposition}\label{height}
The following estimates are uniform in the real surgery
parameters and the two color indices.
\begin{enumerate}
\item For $1/2\le\theta_2\le1$ and $|\theta_1|,|x|\le\theta_2$,
\[
 S(\theta_1,x,\theta_2;0)\le\frac{\Vol(E(W))}{2\pi}-0.0435.
\]
\item On $\overline{\cD}$, the function
$\re V_{\ell,0}(\theta_1,x,\theta_2+\sqrt{-1}h)$ attains its
maximum $\Vol(E(W))/(2\pi)$ only at $(0,0,\theta_{2,*})$.
Moreover $\nabla G(P_*)=0$, and outside the interior of $Q$,
\[
 \re V_{\ell,0}(\theta_1,x,\theta_2+\sqrt{-1}h)
       \le\frac{\Vol(E(W))}{2\pi}-0.0435.
\]
\item Translate $\theta_2$ by $\sqrt{-1}h$ for $m\le0$ and by
$-\sqrt{-1}h$ for $m\ge1$. Then
\[
 \re V_{\ell,m}\le\frac{\Vol(E(W))}{2\pi}-0.0435
\]
on the terminal face for $m\ne0$ and on the connecting faces
over $\partial\cD$ for every $m$. Boundary values are taken by
continuity from the interior.
\end{enumerate}
\end{proposition}

\begin{proof}
The regular ideal octahedron decomposition of $E(W)$
\cite[Section 6]{NR} gives
\[
 \Vol(E(W))=4\sum_{n\ge0}\frac{(-1)^n}{(2n+1)^2}.
\]
Since $\Lambda'(x)=-\log|2\sin\pi x|$, the maximum of $|\Lambda|$
is $\Lambda(1/6)$. We use
\[
 \frac{\Vol(E(W))}{2\pi}>0.583,\qquad 0.1615<\Lambda(1/6)<0.1616 .
\]
The first bound follows from 100 terms of the alternating series.
For the second use the first 100 blocks of six Fourier terms. Each
block in $4\pi\Lambda(1/6)/\sqrt3$ is
$(6n+1)^{-2}+(6n+2)^{-2}-(6n+4)^{-2}-(6n+5)^{-2}$, strictly positive.
Its upper bound obtained by replacing the last two denominators by
$6n+7,6n+8$ telescopes, leaving a tail below $2/601^2$.
\proofheading{Pairing the arguments.}
For $y\ge0$,
\begin{equation}\label{pairing}
 \partial_c\{D(\theta_2+c,y)+D(\theta_2-c,y)\}
 =\log\frac{|1-e^{2\pi\sqrt{-1}(\theta_2-c+\sqrt{-1} y)}|}
               {|1-e^{2\pi\sqrt{-1}(\theta_2+c+\sqrt{-1} y)}|}.
\end{equation}
Subtracting the squared numerator from the squared denominator gives
\[
 4e^{-2\pi y}\sin(2\pi\theta_2)\sin(2\pi c).
\]
For $0<\theta_2<1/2$ the pair
decreases strictly with $|c|$ on $[0,\theta_2]$. For $1/2\le \theta_2\le1$ its maximum
on $|c|\le \theta_2$ occurs at $c=1/2$, by periodicity and symmetry.
At logarithmic singularities use continuity. In the latter range
each of the two pairs is at most $2\Lambda(\theta_2-1/2)$ at $y=0$.
The duplication formula
$\Lambda(2\theta_2)=2\Lambda(\theta_2)+2\Lambda(\theta_2-1/2)$ gives
\begin{align*}
 S(\theta_1,x,\theta_2;0)
 &\le\Lambda(\theta_2)+4\Lambda(\theta_2-1/2)-\Lambda(2\theta_2)\\
 &=-\Lambda(\theta_2)+2\Lambda(\theta_2-1/2)\\
 &\le3\Lambda(1/6)<0.4848<0.5395<\frac{\Vol(E(W))}{2\pi}-0.0435.
\end{align*}

\proofheading{The two directions of translation.}
For $0<x<1$ and $y\ge0$, the identity $\lambda(1-z)=-\lambda(z)$ gives
\[
 \re\left(\frac{\Li_2(e^{2\pi\sqrt{-1}(x-\sqrt{-1} y)})}{2\pi\sqrt{-1}}\right)
   =D(x,y)+\pi y(1-2x).
\]
Thus, for $0\le y\le h$,
\begin{align}
 \re V_{\ell,m}(\theta_1,x,\theta_2+\sqrt{-1} y)
   &=S(\theta_1,x,\theta_2;y)+\pi y(1-2\theta_2)+2\pi my,\label{up}\\
 \re V_{\ell,m}(\theta_1,x,\theta_2-\sqrt{-1} y)
   &=S(\theta_1,x,\theta_2;y)+2\pi(1-m)y.\label{down}
\end{align}
The color terms are purely imaginary while $\theta_1,x$ are real. By
\eqref{pairing} the upper face for $m=0$ is bounded by
\[
 f(\theta_2)=\pi h(1-2\theta_2)+5D(\theta_2,h)-D(2\theta_2,2h).
\]
Define $H(x,y)=\sin(2\pi x)/(\cosh(2\pi y)-\cos(2\pi x))$. Direct
differentiation yields
\begin{equation}\label{H}
 D_{yy}=-D_{xx}=\pi H,\qquad
 \frac{H(2\theta_2,2y)}{H(\theta_2,y)}
 =\frac{\cos(2\pi \theta_2)}{\cosh(2\pi y)+\cos(2\pi \theta_2)}
 \le \tfrac12\quad(0<\theta_2<1/2).
\end{equation}
Consequently $f''(\theta_2)\le-3\pi H(\theta_2,h)<0$. At the candidate critical point,
\[
 G_{\theta_2}(P_*)=\pi\sqrt{-1}(2u_*-1)-3\log(1-T_*)+2\log(1+T_*)=0.
\]
Indeed $-T_*(1+T_*)^2=(1-T_*)^3$, and the arguments of $1-T_*$ and
$1+T_*$ are $-\arctan(1/2)$ and $\arctan(1/3)$, so the imaginary part
lies in $(-\pi,\pi)$. Evenness gives the other two derivatives. Strict
concavity and \eqref{pairing} now give uniqueness.

\proofheading{The value at the maximum.}
Let $\BW(z)=\im\Li_2(z)+\log|z|\arg(1-z)$ be the Bloch--Wigner
dilogarithm, extended continuously across the cut by zero on the real axis.
The imaginary part of $G_{\theta_2}(P_*)=0$ cancels the logarithmic
correction terms, giving
\begin{equation}\label{Bzero}
 2\pi f(\theta_{2,*})=5\BW(T_*)-\BW(T_*^2)=4\BW(\sqrt{-1})=\Vol(E(W)).
\end{equation}
For the middle equality we apply the five-term identity \cite{Zagier}
\[
 \BW(x)+\BW(y)-\BW(xy)
 =\BW\left(\frac{x(1-y)}{1-xy}\right)
  +\BW\left(\frac{y(1-x)}{1-xy}\right)
\]
at $(T_*,T_*)$, $(1+\sqrt{-1},1+\sqrt{-1})$ and $(\sqrt{-1},2)$. Since
$T_* /(1+T_*)=(1+\sqrt{-1})/4$ and
$\BW(z)=\BW(1/(1-z))=-\BW(1/z)=-\BW(1-z)$, we obtain
\begin{align*}
 2\BW(T_*)-\BW(T_*^2)&=2\BW\big((1+\sqrt{-1})/4\big),\\
 2\BW(\sqrt{-1})-\BW(T_*)&=2\BW(2+\sqrt{-1}),\\
 \BW(\sqrt{-1})-\BW(T_*)&=-\BW(2+\sqrt{-1})+\BW\big((1+\sqrt{-1})/4\big).
\end{align*}
Eliminating $\BW\big((1+\sqrt{-1})/4\big)$ and $\BW(2+\sqrt{-1})$ proves \eqref{Bzero}.

\proofheading{A quantitative gap.}
We have $0.176<\theta_{2,*}<0.177$ and $0.128<h<0.129$.
For $\theta_2$ outside $[0.092,0.266]$ use strict concavity and
$f(0.092)<0.5383$, $f(0.266)<0.5339$. Inside this interval, if a color
has modulus at least $\theta_2-0.034$, use \eqref{pairing} to reduce that
modulus to $\theta_2-0.034$ and set the other color to zero. The resulting
upper bound is
\[
 g_1(\theta_2)=\pi h(1-2\theta_2)+3D(\theta_2,h)+D(0.034,h)+D(2\theta_2-0.034,h)-D(2\theta_2,2h).
\]
By \eqref{H}, $g_1''(\theta_2)\le-\pi H(\theta_2,h)-4\pi H(2\theta_2-0.034,h)<0$.
At $\theta_2=0.12951$ its value is below $0.53925$ and its derivative has
modulus less than $0.0001$. The tangent bound thus gives
$g_1(\theta_2)<0.53927<\Vol(E(W))/(2\pi)-0.0435$ throughout.

To obtain the numerical bounds, put $\rho=e^{-2\pi h}=1/\sqrt5$.
The dilogarithm series gives
\[
 \begin{aligned}
 D(x,h)&=\frac{1}{2\pi}\sum_{n\ge1}
             \frac{\rho^n\sin(2\pi nx)}{n^2},\\
 D_x(x,h)&=\sum_{n\ge1}\frac{\rho^n\cos(2\pi nx)}{n}.
 \end{aligned}
\]
After $36$ terms both remainders have modulus at most
$\rho^{37}/(1-\rho)$. At height $2h$ replace $\rho$ by $\rho^2$.
For the trigonometric functions reduce the angles to $[-\pi,\pi]$.
On $[-4,4]$ the Taylor polynomials of degree $47$ for the sine,
cosine and their hyperbolic counterparts have error at most
$81\cdot4^{48}/48!$.

\proofheading{Nonzero frequencies and connecting faces.}
For $m<0$, \eqref{up} gives the upper bound
$\Vol(E(W))/(2\pi)-2\pi h$ on the terminal face. For $m\ge1$,
use \eqref{down} and
$\Li_2(\rho)\le\rho+\rho^2/(4(1-\rho))<0.539$ to obtain
\[
 \frac{6\Li_2(\rho)}{2\pi}<\frac{3\cdot0.539}{\pi}
 <0.515<0.5395<\frac{\Vol(E(W))}{2\pi}-0.0435.
\]
In either direction all connecting faces are bounded by
$S(\theta_1,x,\theta_2;y)+\pi y(1-2\theta_2)$. At $\theta_2=0,1/2$, $S=0$. On a face $|\theta_1|=\theta_2$
or $|x|=\theta_2$, pairing the remaining color gives the upper bound
\[
 g(\theta_2,y)=\pi y(1-2\theta_2)+3D(\theta_2,y)+D(2\theta_2,y)-D(2\theta_2,2y).
\]
For $0<\theta_2<1/4$, \eqref{H} gives
\[
 g_{yy}=\pi\big(3H(\theta_2,y)+H(2\theta_2,y)-4H(2\theta_2,2y)\big)
 \ge\pi\big(H(\theta_2,y)+H(2\theta_2,y)\big)>0.
\]
At $y=0$ the bound is $3\Lambda(1/6)$. At $y=h$ it is the upper-face value at
$(\theta_1,x)=(\theta_2,0)$, which is outside $Q$. For $1/4\le \theta_2<1/2$,
$D_y(2\theta_2,y)=\arg(1-e^{2\pi\sqrt{-1}(2\theta_2+\sqrt{-1} y)})\ge0$, so the last two terms
in $g$ have nonpositive sum. Dropping them gives a convex function of $y$
whose endpoints are bounded by $3\Lambda(1/6)$ and
$\pi h/2+3\Li_2(\rho)/(2\pi)$, respectively.
All the stated bounds are at most $\Vol(E(W))/(2\pi)-0.0435$.
\end{proof}

\subsection{Poisson summation and the cutoff}\label{poissonsec}
For sufficiently small $\eps>0$ set
\[
 \cD_\eps=\{\theta_2\le1/2-\eps,\quad \theta_2-|\theta_1|\ge\eps,\quad \theta_2-|x|\ge\eps\}.
\]
Choose $\eps$ so $Q$ lies in the interior of $\cD_\eps$ and the real
boundary layer and the translated connecting faces there have real part
at most $\Vol(E(W))/(2\pi)-0.0431$. Such a choice follows by compactness from
Proposition~\ref{height}. In taking the boundary layer one uses the
continuous upper bound independent of $m$ obtained by dropping the
nonpositive frequency term, so the same $\eps$ works for all modes.
Let $\chi$ be smooth, even in each color, equal to one on $\cD_\eps$ and
supported in the interior of $\cD_{\eps/2}$, with $0\le\chi\le1$.

For $\ell\in(2\Z+1)^2$ and $m\in\Z$ put
\begin{equation}\label{I}
\begin{aligned}
 I_{\ell,m}
 &=\int_{\mathbb{R}^3}\chi(\theta_1,x,\theta_2)A_N(\theta_1,x,\theta_2)
    \prod_{j=1}^2\sin\frac{\pi(a_j-d_j\ell_j)}{q_j}\\
 &\qquad\cdot e^{(N+\frac12)V_{\ell,m}(\theta_1,x,\theta_2)}
       \,\dd\theta_1\,\dd x\,\dd\theta_2.
\end{aligned}
\end{equation}

\begin{proposition}\label{fourier-formula}
For fixed surgery coefficients, the Reshetikhin--Turaev invariant
has the following Fourier expansion.
\begin{equation}\label{poisson}
\begin{aligned}
 \RT_r(M)
 &=\frac{2(N+\frac12)^3}{\sqrt{-1}\sqrt r}\,
 e^{\pi\sqrt{-1}\left(\frac{N+\frac12}{3}-\frac1{N+\frac12}\right)}
 \prod_{j=1}^2\kappa_{j,r} C_{r,j}\\
 &\quad\cdot\sum_{\substack{\ell\in(2\Z+1)^2\\m\in\Z}}
 (-1)^m c_{1,\ell_1}c_{2,\ell_2}I_{\ell,m}\\
 &\quad+O\!\left(N^C\exp\left\{(N+\tfrac12)
     \left(\frac{\Vol(E(W))}{2\pi}-0.0431\right)\right\}\right).
\end{aligned}
\end{equation}
For each $r$ the series is absolutely convergent.
\end{proposition}
\begin{proof}
By \eqref{rough} and Proposition~\ref{height}, inserting $\chi$ in
\eqref{hab} gives the error term in \eqref{poisson}. On its support
we can use \eqref{exact-grid}. By \eqref{grid}, for large $N$ each
point of the shifted lattice in this support corresponds to a unique
admissible triple $(n_1,n_2,k)$.

For $f\in C_c^\infty(\mathbb R)$ we have
\[
 \sum_{n\in\Z} f\left(\frac{n+\frac12}{N+\frac12}\right)
 =(N+\tfrac12)\sum_{v\in\Z}(-1)^v
 \int_{\mathbb R} f(u)e^{-2\pi\sqrt{-1}\,(N+\frac12)vu}\,\dd u.
\]
We have reversed the Fourier indices in \cite[(4.26)--(4.29)]{CZ}.
Applying the formula successively to $\theta_1,x,\theta_2$ gives
\[
 (N+\tfrac12)^3(-1)^{v_1+v_2+m}
 e^{-2\pi\sqrt{-1}\,(N+\frac12)(v_1\theta_1+v_2x+m\theta_2)} .
\]
For the initial odd residues $\ell^0_j\bmod 2q_j$ set
$\ell_j=\ell^0_j-2q_jv_j$. Then
\begin{align*}
 &V_{\ell^0,0}-2\pi\sqrt{-1}(v_1\theta_1+v_2x+m\theta_2)=V_{\ell,m},\\
 &(-1)^{v_j}c_{j,\ell^0_j}=c_{j,\ell_j},\qquad
 \sin\frac{\pi(a_j-d_j\ell^0_j)}{q_j}
 =\sin\frac{\pi(a_j-d_j\ell_j)}{q_j},
\end{align*}
by \eqref{V} and \eqref{oddSigns}. The map
$(\ell_j^0,v_j)\mapsto\ell_j$ is a bijection onto the odd integers
once representatives have been chosen, also for $q_j=1$. Substitution
gives \eqref{poisson}. For fixed $r$ each of the finitely many
residue sums has a smooth compactly supported integrand. Its Fourier
coefficients are rapidly decreasing.
\end{proof}

In the notation of \cite[(4.32), (5.6)]{CZ}, the distinguished
internal index is $m_2=1$. We have already included its linear
term in \eqref{G}. Indeed, by \eqref{one-cusp-phase}, at $x=0$
the additional term in the potential is
\[
 2\pi\sqrt{-1}(m_2-1)\theta_2=-2\pi\sqrt{-1}\,m\theta_2 .
\]
Thus $m=1-m_2$, and the case to be retained is $m=0$.

\section{The geometry of the critical point}\label{geom}
We first compare the equations for a critical point of \eqref{V}
with the hyperbolic Dehn filling equations. We then evaluate the
critical value by the potential function of Neumann and Zagier,
following \cite[Section 5]{CZ}.

\subsection{Critical point equations}
With $V=V_{\ell,m}$ the three partial derivatives of \eqref{V} are
\begin{equation}\label{doublecrit}
\begin{aligned}
 V_{a_j}&=\pi\sqrt{-1}\left(\left(2+\frac{p_j}{q_j}\right)a_j
                 +\frac{\ell_j}{q_j}\right)
   +\log(1-e^{2\pi\sqrt{-1}(\theta_2-a_j)})\\
 &\hspace{34mm}-\log(1-e^{2\pi\sqrt{-1}(\theta_2+a_j)}),\qquad j=1,2,\\
 V_{\theta_2}&=\pi\sqrt{-1}(2\theta_2-1-2m)
   -\sum_{z\in\cA}\log(1-e^{2\pi\sqrt{-1} z})
   +2\log(1-e^{4\pi\sqrt{-1}\theta_2}).
\end{aligned}
\end{equation}
If $x$ is held fixed at zero, $m=0$ and $\ell_1=\mp1$, the two
equations $V_{\theta_1}=V_{\theta_2}=0$ are precisely
\cite[(5.8)--(5.9)]{CZ}. In the closed case $x$ also varies,
and $V_x=0$ imposes the second surgery equation.

\subsection{Comparison with the geometric equations}\label{gluingeq}
In this section write $a=a_1=\theta_1$ and $b=a_2$ for the color
coordinates. This frees the letter $x$ for a tetrahedron shape.
The four-tetrahedron description of the Whitehead link is due to Neumann
and Reid \cite[Section 6]{NR}. We use the conjugated equations of
\cite[(5.15)--(5.17) and Remark 5.2]{CZ}. In this convention the complete
shapes are $w=x=y=z=-\sqrt{-1}$. Write $H_d=\log d$ and $P_d=\log(1-d)$ for a
shape $d$, with branches continued from principal values there. The edge
equations are
\begin{equation}\label{edges}
 \sum_{d=w,x,y,z}H_d=-2\pi\sqrt{-1},\qquad P_w+P_x=P_y+P_z .
\end{equation}
Writing $(y_1,y_2)=(y,z)$, the logarithms of the meridional and longitudinal
similarity multipliers are
\begin{equation}\label{peripheral}
 \begin{split}
 u_j&=\log(w-1)+H_x+H_{y_j}-\log(y_j-1)+\pi\sqrt{-1},\\
 v_j&=2(H_x+H_{y_j})+2\pi\sqrt{-1} .
 \end{split}
\end{equation}
These are logarithms of multipliers, equivalently of squared eigenvalues
with a consistent choice of fixed point. In particular the filling angle
is measured in units of $2\pi$, and all four logarithms vanish at the
complete structure.

Take $\ell=(-\tau,-\tau)$, $0\le\tau\le1$, and $m=0$.
Proposition~\ref{crit} constructs a real analytic family of critical
points using only \eqref{V} and Lemmas~\ref{smallcritical}
and~\ref{hessian}. We use here the following bounds from that
proposition. With $a=a_1^\ell$, $b=a_2^\ell$ and
$\theta_2=u_*+s^\ell$,
\begin{equation}\label{geobox}
 |a|,|b|\le0.088,\qquad |\theta_2-u_*|\le0.0241,\qquad
 \im a_j<0\quad(\tau>0).
\end{equation}
Put
\[
 A=e^{2\pi\sqrt{-1} a},\quad B=e^{2\pi\sqrt{-1} b},\quad T=e^{2\pi\sqrt{-1} \theta_2},
 \quad (A_1,A_2)=(A,B)
\]
and define
\[
 M_0=(1-AT)(1-BT),\quad N_0=(T-A)(T-B),\quad
 C=T(1+AB-(A+B)T).
\]
The $\theta_2$ equation is $G_{\theta_2}=0$, since the surgery terms do not contain $\theta_2$.
Taking partial derivatives in \eqref{G} before restricting to the critical
point and then exponentiating gives
\begin{equation}\label{F}
 \exp G_{a_j}=\frac{A_j-T}{1-A_jT},\qquad
 F:=M_0N_0+ABT(1-T)(1+T)^2=0 .
\end{equation}
Dividing $F$ by $AB$ and using $V_{a_j}=0$, we obtain the
analogue of \cite[(5.10)--(5.11)]{CZ},
\[
 \begin{aligned}
 &\prod_{j=1}^2\big(1-(A_j+A_j^{-1})T+T^2\big)
           +T(1-T)(1+T)^2=0,\\
 &A_j^{p_j}\left(\frac{A_j-T}{1-A_jT}\right)^{2q_j}
       =e^{2\pi\sqrt{-1}\tau},\qquad j=1,2.
 \end{aligned}
\]
At $A=B=1$ the first equation reduces to
$(1-T)(1-2T+5T^2)=0$. We take the root $T_*$ of
Proposition~\ref{height}. At $\tau=1$ the right hand sides of the
last two equations are both one. To determine the filling angles
we must also keep track of the logarithms.

\begin{lemma}\label{shapes}
Along this path, the four numbers
\begin{equation}\label{shape}
 w=\frac{M_0}C,\qquad x=\frac{N_0}C,\qquad
 y=\frac C{(1-AT)(T-B)},\qquad z=\frac C{(1-BT)(T-A)}
\end{equation}
lie in the lower half-plane. They satisfy \eqref{edges}, and their
peripheral logarithms are
\begin{equation}\label{uv}
 u_j=2\pi\sqrt{-1} a_j,\qquad v_j=2G_{a_j},\qquad
 p_j u_j+q_jv_j=2\pi\sqrt{-1}\tau .
\end{equation}
\end{lemma}
\begin{proof}
The desired identities for the longitudes suggest setting
$-xy=\exp G_a$ and $-xz=\exp G_b$. Together with $wxyz=1$ they determine
$w,y,z$ in terms of $x$. The choice $x=N_0/C$ in \eqref{shape} implements
the two meridian identities, as we verify below, including the locus $A=B$.

First control the arguments. Put $c=\cot(\pi \theta_2)$, $r_j=\tan(\pi a_j)$,
$J_0=(c+\sqrt{-1})(1-\sqrt{-1}\,c r_1r_2)$. The factorizations
\[
 \begin{aligned}
  1-A_jT&=(1-T)e^{\pi\sqrt{-1}a_j}
             (\cos\pi a_j+c\sin\pi a_j),\\
  T-A_j&=-(1-T)e^{\pi\sqrt{-1}a_j}
             (\cos\pi a_j-c\sin\pi a_j)
 \end{aligned}
\]
give
\[
 \begin{aligned}
 w&=-\sqrt{-1}(1+c r_1)(1+c r_2)/J_0,&
 x&=-\sqrt{-1}(1-c r_1)(1-c r_2)/J_0,\\
 y&=\frac{-\sqrt{-1} J_0}{(1+c r_1)(1-c r_2)},&
 z&=\frac{-\sqrt{-1} J_0}{(1-c r_1)(1+c r_2)} .
 \end{aligned}
\]
Here $C=2T(1-T)e^{\pi\sqrt{-1}(a+b)}\cos(\pi a)\cos(\pi b)(1-\sqrt{-1} c r_1r_2)$.
Lemma~\ref{smallcritical} gives $|c+\sqrt{-1}-1|<0.1894$ and $|c|<1.604$.
The positive Taylor coefficients of the tangent give
$|r_j|\le\tan(0.088\pi)<0.284$. Thus all denominators are nonzero.
Each argument differs from its initial value $-\pi/2$ by at most
\[
 \arcsin(0.19)+2\arcsin(0.456)+\arcsin(0.130)<1.28<\pi/2,
\]
by the angular radius of a disk about one.
Now put $U=1-(A+B+AB)T$ and $J=AB-(1+A+B)T$. Multiplication gives
\begin{align*}
 F&=UN_0+ABC(1+T)=JM_0+C(1+T),\\
 w-1&=(1-T)U/C,\qquad x-1=(1-T)J/C,\\
 y-1&=\frac{B(1-T^2)}{(1-AT)(T-B)},\qquad
 z-1=\frac{A(1-T^2)}{(1-BT)(T-A)} .
\end{align*}
Consequently $wxyz=1$, and $F=0$ implies
\begin{align*}
 \frac{(1-w)(1-x)}{(1-y)(1-z)}
 &=\frac{UJM_0N_0}{ABC^2(1+T)^2}=1,\\
 -\frac{(w-1)xy}{y-1}&=-\frac{UN_0}{BC(1+T)}=A,\qquad
 -\frac{(w-1)xz}{z-1}=-\frac{UN_0}{AC(1+T)}=B .
\end{align*}
Hence $\exp u_j=A_j$ and $\exp(v_j/2)=-xy_j=\exp G_{a_j}$.
Every possible integral multiple of $2\pi\sqrt{-1}$ in the logarithmic identities
is constant on the path. Evaluation at $\tau=0$ proves \eqref{edges}
and the first two equalities of \eqref{uv}. The last follows from
$2q_j\partial_{a_j}V_{\ell,0}=0$.
\end{proof}

We now compute the cusp modulus in our marking. By \eqref{F}
and \eqref{uv}, with the logarithm equal to zero at $u_j=0$,
\[
 \frac{v_j}{2}=\log\frac{e^{u_j}-T}{1-Te^{u_j}}
       =\frac{1+T}{1-T}u_j+O(u_j^2).
\]
The expansion is uniform for $T$ near $T_*$, since the quotient is
one at $u_j=0$ for every such $T$. The two peripheral similarities
have a common fixed point for $\tau>0$. Hence the ratio of their
translation parts tends to
\[
 \lim_{\tau\to0^+}\frac{e^{v_j}-1}{e^{u_j}-1}
 =\lim_{\tau\to0^+}\frac{v_j}{u_j}
 =2\frac{1+T_*}{1-T_*}=2+2\sqrt{-1}.
\]

\subsection{Completion of the ends}
We give the completion argument to check that the peripheral logarithms in
\eqref{uv} have the correct winding numbers. Conjugate the shapes of
Lemma~\ref{shapes} to give positively oriented tetrahedra. Their gluing
equations hold and the angle sums about the edges remain $2\pi$ by
continuity from the complete structure. They define a hyperbolic metric on
the interior of $E(W)$. For $\tau>0$ both meridian multipliers have modulus
different from one since $\re u_j=-2\pi\im a_j>0$.

Fix one end and send its ideal vertex to infinity in the upper half-space
model. Use horizontal coordinate $\zeta\in\C$ and height $H>0$. The
triangles at the ideal vertex give an oriented similarity structure on the
link torus. The edge equations ensure that there are no singularities at
the vertices of these triangles. The two peripheral similarities commute,
so they have a common finite fixed point $c$, since one has nonunit scale.
The planar vector field $\zeta-c$ is equivariant under both similarities.
Pull it back by the developing map. The resulting vector field on the torus
has only zeros of index $+1$, if any. The Euler characteristic is zero,
so there are no zeros. On the universal cover $\log(\zeta-c)$ is
therefore defined. Its coordinate changes are translations. The resulting
flat metric on the compact torus is complete, hence the developing map in
this coordinate takes the universal cover isometrically onto $\C$.

The periods of this translation structure exponentiate to the peripheral
multipliers. They agree with the conjugates of $u_j,v_j$ up to multiples
of $2\pi\sqrt{-1}$ and a simultaneous change of sign if inverse holonomy is used.
To determine the multiples, normalize one developed triangle continuously
as $\tau$ tends to zero. The meridian tends to a nontrivial translation,
so its finite fixed point $c$ tends to infinity. Representatives of the
two generators composed of finitely many segments have developed images
of bounded length in a bounded set. Their periods, the integrals of
$\dd\zeta/(\zeta-c)$, tend to zero. By continuity the integer differences
are zero for $0<\tau\le1$.

For fixed $\tau>0$ the condition $H/|\zeta-c|>K$ defines a neighborhood
of the end for all sufficiently large $K$. Indeed the ratio is invariant
under the similarities. On a finite set of lifted fundamental triangles
$|\zeta-c|$ is bounded below by a positive number. Above a sufficiently
large height each tetrahedral corner is a vertical prism over its
triangle. The neighborhoods can thus be chosen inside these corners and
disjoint from one another before the prescribed face identifications.
If $\rho$ denotes distance to the vertical axis through $c$, then
\[
 \sinh\rho=|\zeta-c|/H,\qquad
 \text{axial coordinate}=\log|\zeta-c|+\log\coth\rho .
\]
The angular coordinate is $\arg(\zeta-c)$. Together with the global flat
coordinate on the lifted torus this identifies the lifted end with the
universal cover of a punctured tube about the axis. At $\tau=1$ the
primitive filling slope has period $\pm2\pi\sqrt{-1}$ by \eqref{uv}. Complete
it to an integral basis. The second period has nonzero real part because
the periods span a planar lattice. The full rotation acts on the universal
cover by a nontrivial deck translation. Quotienting by that translation,
adjoining the axis and then quotienting by the second screw motion gives
a smooth hyperbolic solid torus with the prescribed meridian. Completing
both ends gives the closed hyperbolic manifold $M$.

\subsection{The critical value and the complex volume}
\begin{proposition}\label{critical-volume}
At the critical point $P$ of $V_{(-1,-1),0}$ in \eqref{geobox},
\[
 \begin{aligned}
 &2\pi V_{(-1,-1),0}(P)
    +2\pi^2\sqrt{-1}\left(\frac56+\sum_{j=1}^2\frac{p'_j}{2q_j}\right)\\
 &\qquad\equiv\Vol(M)+\sqrt{-1}\operatorname{CS}(M)
       \pmod{\pi^2\sqrt{-1}\Z},
 \end{aligned}
\]
where $p'_j=-d_j$. In particular, $2\pi\re V_{(-1,-1),0}(P)=\Vol(M)$.
\end{proposition}
\begin{proof}
On the graph $G_{\theta_2}=0$ of Lemma~\ref{smallcritical} put
\[
 \Psi(u_1,u_2)=2\pi\sqrt{-1}
      \left(G(a_1,a_2,\theta_2)+\frac{5\pi\sqrt{-1}}6\right),
 \qquad u_j=2\pi\sqrt{-1}\,a_j.
\]
The edge and peripheral identities of Lemma~\ref{shapes} hold
on this graph before imposing the two filling equations. Indeed,
the bounds on the arguments hold on the whole bidisc, and the
logarithms agree at its center. As in \cite[(5.39)--(5.49)]{CZ},
differentiating on the graph gives
\[
 \frac{\partial\Psi}{\partial u_j}
 =G_{a_j}+G_{\theta_2}\frac{\partial\theta_2}{\partial a_j}
 =\log\frac{A_j-T}{1-A_jT}=\frac{v_j}{2},
 \qquad j=1,2.
\]
Here the term containing $\partial\theta_2/\partial a_j$ vanishes by
the internal equation. The logarithm is continued from zero at the
complete structure. For $V=V_{(-1,-1),0}$, formula \eqref{V} gives
\begin{align*}
 &2\pi\sqrt{-1}\left[V+\pi\sqrt{-1}
      \left(\frac56+\sum_{j=1}^2\frac{p'_j}{2q_j}\right)\right]\\
 &\qquad=\Psi(u_1,u_2)+\sum_{j=1}^2\left(
     \frac{p_j u_j^2}{4q_j}-\frac{\pi\sqrt{-1}\,u_j}{q_j}
                -\frac{\pi^2p'_j}{q_j}\right).
\end{align*}
The derivative with respect to $u_j$ is
$(p_ju_j+q_jv_j-2\pi\sqrt{-1})/(2q_j)$. Thus the two critical
equations on the graph are exactly the logarithmic filling equations
at $\tau=1$.

\proofheading{The volume.}
The volume along the path, with the conjugated convention of \eqref{edges},
is $\mathcal W=-\sum_{d=w,x,y,z}\BW(d)$.
For complex functions define the real alternating expression
\[
 [f,g]=\re f\,\dd\im g-\re g\,\dd\im f.
\]
It is unchanged by adding imaginary constants. The differential
$\dd\BW(d)=[H_d,P_d]$ and \eqref{edges} yield
\begin{align*}
 \sum_d \dd\BW(d)
 &=[H_x+H_y,P_y-P_w]+[H_x+H_z,P_z-P_w]\\
 &=\sum_{j=1}^2[v_j/2,v_j/2-u_j]
   =\tfrac12\sum_{j=1}^2[u_j,v_j].
\end{align*}
Thus $\dd\mathcal W=-\tfrac12\sum_j[u_j,v_j]$. Comparing this
with the real part of
\[
 \dd(2\pi G)=\frac{\dd\Psi}{\sqrt{-1}}
   =\sum_{j=1}^2\frac{v_j\,\dd u_j}{2\sqrt{-1}}
\]
gives the volume formula
\begin{equation}\label{volform}
 \mathcal W=2\pi\re G-\tfrac12\sum_j\re u_j\,\im v_j,
\end{equation}
where the constant is zero by \eqref{Bzero}. At $\tau=1$ put
$P=(a_1,a_2,\theta_2)$. Then
\begin{align*}
 2\pi\re(V-G)
 &=\sum_j\re\left(\frac{p_j u_j^2}{4\sqrt{-1} q_j}-\frac{\pi u_j}{q_j}\right)\\
 &=\sum_j\frac{\re u_j}{2q_j}(p_j\im u_j-2\pi)
 =-\tfrac12\sum_j\re u_j\,\im v_j .
\end{align*}
The core geodesics have measure zero. Hence \eqref{volform} gives
\begin{equation}\label{filled}
 2\pi\re V(P)=\mathcal W(1)=\Vol(M).
\end{equation}

\proofheading{The complex volume.}
We adopt the convention of \cite[Remark 5.2 and Section 5.4]{CZ}.
Explicitly, $\Vol(M)+\sqrt{-1}\operatorname{CS}(M)$ denotes the
conjugate of Neumann's complex volume for the positively oriented
tetrahedra with parameters $\overline d$. This specifies the
Chern--Simons sign in \eqref{filled-cv}.

Let $\mathcal T$ denote the conjugate of the tetrahedral term
in Neumann's filling formula \cite[Theorem 14.5]{NBloch}, before the
two core lengths are subtracted. We compute its variation in the
four tetrahedra of \eqref{shape}. By Lemma~\ref{shapes}, the
logarithms continue from the complete point for $0\le\tau\le1$.
Put $\Delta H_d=H_d-H_d(0)$, $\Delta P_d=P_d-P_d(0)$.
In \cite[Theorem 1 and Section 3]{NCom} the logarithmic formula
allows any complex solution of the linear edge and completeness
equations. We take $c=Z^0/(\pi\sqrt{-1})$ in the notation of that
theorem, where $Z^0$ is the vector of complete logarithms for the
positive shapes. This choice computes the variation of the sum
without choosing integral flattenings on individual tetrahedra.
After conjugation, the tetrahedral sum agrees up to a constant with
\[
 \sqrt{-1}\sum_d\left(\Li_2(d)+\frac12 H_dP_d
       -\frac12 H_d(0)P_d+\frac12 P_d(0)H_d\right).
\]
Since $\dd\Li_2(d)=-P_d\,\dd H_d$, we obtain
\[
 \dd\mathcal T=\frac{\sqrt{-1}}2\sum_d
  \left(\Delta H_d\,\dd P_d-\Delta P_d\,\dd H_d\right).
\]
Subtracting the complete values in \eqref{edges} and
\eqref{peripheral} gives
\begin{align*}
 &\sum_d\Delta H_d=0,\qquad
 \Delta P_w+\Delta P_x=\Delta P_y+\Delta P_z,\\
 &\Delta H_x+\Delta H_{y_j}=v_j/2,\qquad
 \Delta P_{y_j}-\Delta P_w=v_j/2-u_j .
\end{align*}
Eliminating $\Delta H_w$ and $\Delta P_x$ yields
\begin{align*}
 \dd\mathcal T
 &=\frac{\sqrt{-1}}2\sum_{j=1}^2
 \left[\frac{v_j}2\,\dd\left(\frac{v_j}2-u_j\right)
      -\left(\frac{v_j}2-u_j\right)\dd\frac{v_j}2\right]\\
 &=\frac{\sqrt{-1}}4\sum_{j=1}^2(u_j\,\dd v_j-v_j\,\dd u_j)
 =\dd\left(\frac{\Psi}{\sqrt{-1}}
       -\sum_{j=1}^2\frac{u_jv_j}{4\sqrt{-1}}\right).
\end{align*}
The complete value fixes the constant. In fact, setting the second color equal to zero
in \eqref{G} gives exactly the potential of \cite[(5.39)]{CZ}
after adding $5\pi\sqrt{-1}/6$. Hence by
\cite[(5.49)--(5.51)]{CZ} and \cite[Corollary 14.6]{NBloch},
\[
 \mathcal T(0)\equiv
 2\pi\left(G(P_*)+\frac{5\pi\sqrt{-1}}6\right)
 =\frac{\Psi(0,0)}{\sqrt{-1}}
 \pmod{\pi^2\sqrt{-1}\Z}.
\]
Integrating from $\tau=0$ to $\tau=1$ now gives
\[
 \mathcal T(1)\equiv\frac{\Psi(u_1,u_2)}{\sqrt{-1}}
           -\sum_{j=1}^2\frac{u_jv_j}{4\sqrt{-1}}
               \pmod{\pi^2\sqrt{-1}\Z}.
\]

Take $p'_j=-d_j$, $q'_j=(1+p_jd_j)/q_j$. The two classes
$(p_j,q_j)$ and $(-q'_j,p'_j)$ have determinant one. By \eqref{uv}
at $\tau=1$,
\[
 v_j=\frac{2\pi\sqrt{-1}-p_ju_j}{q_j},\qquad
 \gamma_j=-q'_ju_j+p'_jv_j=\frac{2\pi\sqrt{-1}\,p'_j-u_j}{q_j}.
\]
Since $\re\gamma_j=-\re u_j/q_j<0$, the complex length of the
$j$th core for the positively oriented tetrahedra is
$-\overline{\gamma_j}$ modulo $2\pi\sqrt{-1}\Z$.
Thus the core correction $-\pi/2$ times this length becomes
$\pi\gamma_j/2$ after conjugation. We obtain the two-cusp form
of the Neumann--Zagier and Yoshida formula \cite{NZ85,Yoshida85},
\begin{equation}\label{filled-cv}
\begin{aligned}
 \Vol(M)+\sqrt{-1}\,\operatorname{CS}(M)
 &\equiv\frac{\Psi(u_1,u_2)}{\sqrt{-1}}
   +\sum_{j=1}^2\left(-\frac{u_jv_j}{4\sqrt{-1}}
                  +\frac{\pi\gamma_j}{2}\right)\\
 &\hspace{40mm}\pmod{\pi^2\sqrt{-1}\Z}.
\end{aligned}
\end{equation}
Substituting $u_j=2\pi\sqrt{-1}\,a_j$, we find
\[
 -\frac{u_jv_j}{4\sqrt{-1}}+\frac{\pi\gamma_j}{2}
 =2\pi^2\sqrt{-1}\left(\frac{p_j a_j^2}{2q_j}
                  -\frac{a_j}{q_j}+\frac{p'_j}{2q_j}\right).
\]
The continued fractions therefore specify the following lift of
\eqref{filled-cv} and the exact exponential in \eqref{main-exp},
\begin{equation}\label{lift}
 \begin{aligned}
 \mathcal V_*&=2\pi\left(V_{(-1,-1),0}(P)
                       +\pi\sqrt{-1}\left(\frac56+
                                  \sum_{j=1}^2\frac{p'_j}{2q_j}\right)\right),\\
 e^{(N+\frac12)V_{(-1,-1),0}(P)}
 &=e^{-\pi\sqrt{-1}\,(N+\frac12)(5/6+\sum_j p'_j/(2q_j))}
        e^{r\mathcal V_* /(4\pi)}.
 \end{aligned}
\end{equation}
\end{proof}

For example, replacing one $p'_j$ by $p'_j-kq_j$ in \eqref{lift}
changes $\mathcal V_*$ by $-k\pi^2\sqrt{-1}$. The two factors in
the second line then acquire the reciprocal multipliers
$e^{\pi\sqrt{-1}\,rk/4}$ and $e^{-\pi\sqrt{-1}\,rk/4}$.
The kernel in Lemma~\ref{odd} always uses the fixed integer $d_j$
from its chain.

\section{Asymptotic expansion of the Reshetikhin--Turaev invariant}\label{local}
We now study the Fourier coefficients in
Proposition~\ref{fourier-formula}. As in \cite[Section 6]{CZ},
we first prepare the estimates for the saddle point method. We treat the cases $m\ne0$
and $m=0$ in Sections~\ref{other-modes} and~\ref{sum}, respectively.
The integration over the second color $x$ requires a Hessian
estimate in three variables.

\subsection{Preparations}\label{saddle}
Write $\Phi_\ell(\theta_1,x,s)=V_{\ell,0}(\theta_1,x,u_*+s)$.
The real domain in these coordinates is $Q$ with its third coordinate
shifted by $-\theta_{2,*}$. We use the same letter for this translate when the
coordinates are $(\theta_1,x,s)$. The first step is to solve the internal
equation locally. We need bounds on the two color derivatives after
substitution, since their first nonlinear terms partly cancel.

\begin{lemma}\label{smallcritical}
On a neighborhood of the closed bidisc $|\theta_1|,|x|\le0.088$ there are
holomorphic functions $s,f_1,f_2$, even in each color, such that
$s(0,0)=0$ and, for $\theta_2=u_*+s$, $a_1=\theta_1$, $a_2=x$,
\[
 G_{\theta_2}(\theta_1,x,\theta_2)=0,\qquad G_{a_j}(\theta_1,x,\theta_2)=-2\pi a_j f_j(\theta_1,x).
\]
With $c_0=1-\sqrt{-1}$ the bounds on the bidisc are
\[
 |\cot(\pi \theta_2)-c_0|<0.1894,\qquad |s|<0.0241,\qquad
 |f_j-c_0|<0.118 .
\]
\end{lemma}
\begin{proof}
Write $\gamma_j=\pi a_j$, $A_j=\sin^2 \gamma_j$, $c=\cot(\pi \theta_2)$,
$d=c-c_0$, $K=1+c^2$. At the complete point $c=c_0$. Differentiating
\eqref{G} before imposing the critical equation gives
\[
 \exp G_{\theta_2}=\frac{\sqrt{-1}(c+\sqrt{-1})c^2}{2(1-KA_1)(1-KA_2)},\qquad
 \exp G_{a_j}=\frac{\sin(\pi \theta_2-\gamma_j)}{\sin(\pi \theta_2+\gamma_j)} .
\]
Since $1-\sqrt{-1}(c+\sqrt{-1})c^2/2=-\sqrt{-1}(c-\sqrt{-1})((c+\sqrt{-1})^2-1)/2$,
the equation $\exp G_{\theta_2}=1$ becomes
$(c+\sqrt{-1})-(c+\sqrt{-1})^{-1}=2\sqrt{-1} S$, where $S=A_1+A_2-KA_1A_2$.
Thus the branch through the complete point is given by
\begin{equation}\label{majorimplicit}
 d=\sqrt{-1} S+\sqrt{1-S^2}-1,\qquad
 \pi s=-\arctan\frac{d}{1+c_0c} .
\end{equation}
All elementary functions here take their branches at zero, with
the square root equal to one there. The identity
$G_{a_j}=-2\pi a_j f_j$ follows by taking logarithms of the
sine quotient above and setting
\begin{equation}\label{majorf}
 f_j=\frac{\operatorname{arctanh}(c\tan \gamma_j)}{\gamma_j}
 =c+cK\int_0^1\frac{\sin^2(v\gamma_j)}{1-K\sin^2(v\gamma_j)}\,\dd v .
\end{equation}
The integral follows by differentiation and removes the singularity
at $\gamma_j=0$.

We justify these formulas on the stated domain and bound the errors.
For a series $P$ in $X=\gamma_1^2$, $Y=\gamma_2^2$, write $[P]_n$ for the sum
of absolute values of its coefficients of total degree $n$. A majorant
is a nonnegative series in $u$ whose coefficient of $u^n$ dominates
$[P]_n$ for every $n$. Put $u_0=(0.088\pi)^2$, $A=\sinh^2\sqrt u$ and
define the series $D$ by iteration from zero,
\[
 C=\sqrt5+2\sqrt2D+D^2,\qquad S_+=2A+CA^2,\qquad
 D=S_++1-\sqrt{1-S_+^2}.
\]
Here $|1+c_0^2|=\sqrt5$, so iteration majorizes the series of $d$
in \eqref{majorimplicit}. At $u=u_0$, inserting $D=0.1894$ on the
right gives $S_+<0.175$, $CA<0.221$ and a new value of $D$ below
$0.189315$. Monotone iteration therefore converges. Indeed the same
strict inequalities hold at a slightly larger radius. Each coefficient
stabilizes after finitely many iterations, since $D$ occurs on the
right only through $CA^2$. This proves convergence on a neighborhood
of the closed bidisc and the bound on $d$.
In particular,
\[
 |1+c_0c|=|1+c_0^2+c_0d|
 \ge\sqrt5-\sqrt2\,|d|>\sqrt5-0.1894\sqrt2>0 .
\]
This justifies division in \eqref{majorimplicit}.

Majorants for $\pi s$ and $f_j-c_0$ are, respectively,
\begin{align*}
 T&=\operatorname{arctanh}\frac{D}{\sqrt5-\sqrt2D},\\
 F&=D+(\sqrt{10}+\sqrt{37}D+3\sqrt2D^2+D^3)
 \left(\frac{\sinh(2\sqrt u)}{4\sqrt u}-\frac12+
                  \frac{CA^2}{5(1-CA)}\right).
\end{align*}
For $F$, expand $cK$ in powers of $d$ and use
$|1+3c_0^2|=\sqrt{37}$. In \eqref{majorf} the first power of
$\sin^2(v\gamma_j)$ is majorized by $\sinh^2(v\sqrt u)$ and integrated
exactly. For powers $k\ge2$ use the coefficientwise bound
$\sinh^{2k}(v\sqrt u)\le v^4 A^k$ on $0\le v\le1$.
At $u_0$ one obtains $T<0.096528$, $F<0.324917$.
Already these bounds give
$\re(\theta_2\pm a_j)>0.176-0.096528/\pi-0.088>0.057$ and
$|c\tan \gamma_j|\le(\sqrt2+0.1894)\tan(0.088\pi)<0.46$.
All arguments stay inside their strips and all denominators are nonzero. The logarithmic identities of
the lemma now follow by continuity from the complete point.

To sharpen these estimates, we use the cancellations in the first
five homogeneous parts. For instance,
\[
 f_1-c_0=-X/3+\sqrt{-1}\,Y+O((|X|+|Y|)^2).
\]
Truncate the series in $X,Y$ and the majorants in $u$ at total
degree five. Starting with $d=D=0$, iterate \eqref{majorimplicit}
and the equation for $D$ five times. In \eqref{majorf}, integrate
each power $v^k$ by replacing it with $1/(k+1)$. This gives the
following lower bounds for the differences of coefficients.
\[
\begin{array}{@{}lrrrrr@{}}
 \toprule
 n&1&2&3&4&5\\
 \midrule
 {}[u^n]T-[\pi s]_n&0&2.326&11.198&51.399&232.39\\
 {}[u^n]F-[f_1-c_0]_n&1.7207&8.6134&38.320&182.327&896.35\\
 \bottomrule
\end{array}
\]
For the bounds at $u_0$, use the first twelve terms of
$A=\sum_{n\ge1}2^{2n-1}u^n/(2n)!$ and bound the tail by twice the
next term. The same estimate applies after integrating
$\sinh^2(v\sqrt u)$ over $0\le v\le1$. For
$\operatorname{arctanh} x$ the tail after degree nineteen is
bounded by $x^{21}/(1-x^2)$ for $0\le x<1$.

Multiplying the entries in column $n$ by $u_0^n$ and subtracting
the row sums from the majorants gives
\begin{align*}
 |\pi s|&<0.096528-2.326u_0^2-11.198u_0^3
               -51.399u_0^4-232.39u_0^5\\
        &<0.075581<0.0241\pi,\\
 |f_1-c_0|&<0.324917-1.7207u_0-8.6134u_0^2-38.320u_0^3\\
        &\qquad-182.327u_0^4-896.35u_0^5
          <0.117420<0.118 .
\end{align*}
Interchanging $X,Y$ gives the same estimate for $f_2$.
\end{proof}

\proofheading{The Hessian matrix.}
For a holomorphic function $\Phi_\ell$ the Cauchy--Riemann equations give
\[
 \operatorname{Hess}_Y\re\Phi_\ell(X+\sqrt{-1}Y)
 =-\operatorname{Hess}_X\re\Phi_\ell(X+\sqrt{-1}Y)
 =-\re\Phi_\ell''(X+\sqrt{-1}Y).
\]
We prove the three-variable version of the definiteness estimate
used in \cite[Proposition 6.1 and Section 7.2]{CZ}.
\begin{lemma}\label{hessian}
On $X+\sqrt{-1} Y$, where $X\in Q$ in shifted coordinates,
$|Y_1|,|Y_2|\le0.088$, $|Y_3|\le0.0241$, there exists an absolute
$\nu>0$ such that
\[
 -\re\Phi_\ell''(X+\sqrt{-1} Y)[v,v]\ge\nu |v|^2\qquad(v\in\mathbb{R}^3).
\]
\end{lemma}
\begin{proof}
Write $\theta_2=\alpha+\sqrt{-1} y=u_*+s$, so that $0.103<y<0.154$.
The negative real Hessian divided by $\pi$ has quadratic form
\[
 (H(\alpha,y)-4H(2\alpha,2y))v_3^2+
 \sum_{j=1}^2\big\{H_{j,+}(v_3+v_j)^2+H_{j,-}(v_3-v_j)^2\big\},
\]
where $H_{j,\pm}=H(\re(\theta_2\pm a_j),\im(\theta_2\pm a_j))$.
Indeed $-\re\lambda''(\theta_2)=\pi H(\alpha,y)$, and the surgery terms have purely
imaginary Hessian. All four $H_{j,\pm}$ are positive since the real
arguments belong to $[0.034,0.498]$. Minimizing in $v_j$ at fixed $v_3$
replaces its pair by $4v_3^2/(H_{j,+}^{-1}+H_{j,-}^{-1})$.

To compare with \cite[(7.17)--(7.21)]{CZ}, fix $x$ real and set
\[
 b=\tfrac12 H_{1,+},\quad c=\tfrac12 H_{1,-},\quad
 d=\tfrac12\big(H_{2,+}+H_{2,-}+H(\alpha,y)-4H(2\alpha,2y)\big).
\]
The restriction to $v_2=0$, including the factor $\pi$, is
\[
 2\pi\begin{pmatrix} b+c&b-c\\ b-c&b+c+d \end{pmatrix}.
\]
By holomorphy this is the Hessian of the real part with respect to
the two imaginary shifts in $\theta_1,\theta_2$. We need the full
quadratic form above, also for complex $x$.

Put $u=\cos(2\pi \alpha)$ and $w=\cosh(2\pi y)$.
By \eqref{H} the coefficient to be overcome is
\[
 4H(2\alpha,2y)-H(\alpha,y)=H(\alpha,y)(3u-w)/(u+w).
\]
It is nonpositive for $\alpha\ge0.185$. Otherwise the smaller real argument
in each pair lies in $[0.033,0.185]$ and the larger in $[0.09,0.337]$.
To bound $4H(2\alpha,2y)-H(\alpha,y)$ from above, use
$H(\alpha,y)\le1/\sinh(2\pi y)$, $u\le\cos(0.18\pi)$ and the
lower endpoint of each $y$ interval below. For the lower bounds
on $H_{j,\pm}$, the absolute value of each imaginary argument is
at most the upper endpoint plus $0.088$. For fixed imaginary
argument $t$, the derivative of $H(x,t)$ in $x$ has the sign of
$\cosh(2\pi t)\cos(2\pi x)-1$. Thus the minimum on either real
interval is attained at an endpoint. Substituting these endpoints
gives
\[
\begin{array}{@{}c@{\quad}c@{\quad}c@{\quad}c@{}}
 \toprule
 y&4H(2\alpha,2y)-H(\alpha,y)
 &\min\limits_{0.033\le x\le0.185}H(x,t)
 &\min\limits_{0.09\le x\le0.337}H(x,t)\\
 \midrule
 {}[0.103,0.125]&<0.923&>0.194&>0.333\\
 {}[0.125,0.154]&<0.643&>0.145&>0.292\\
 \bottomrule
\end{array}
\]
Here $t=0.125+0.088$ and $t=0.154+0.088$ in the first and second
rows, respectively. Hence
\[
 \begin{aligned}
 \sum_{j=1}^2\frac4{H_{j,+}^{-1}+H_{j,-}^{-1}}
 &>
 \begin{cases}
  8/(1/0.194+1/0.333),&y\le0.125,\\
  8/(1/0.145+1/0.292),&y>0.125
 \end{cases}\\
 &>4H(2\alpha,2y)-H(\alpha,y).
 \end{aligned}
\]
This proves positive definiteness. Compactness gives a uniform
$\nu>0$.
\end{proof}

\proofheading{Existence and uniqueness of the critical point.}
We use the opposite-face inequalities of the
Poincar\'e--Miranda theorem as in \cite[Lemmas 7.5--7.6 and
Proposition 7.7]{CZTwistI} and \cite[Proposition 7.4]{CZ}.
We give the estimates for all six pairs of faces.
\begin{proposition}\label{crit}
Under \eqref{length}, for each $\ell\in[-1,1]^2$ the phase $\Phi_\ell$
has a unique critical point $Z_\ell=(a_1^\ell,a_2^\ell,s^\ell)$ in
\[
                 |\theta_1|,|x|\le0.088,\qquad |s|\le0.0241.
\]
It lies in the interior and varies real analytically. In particular
\begin{equation}\label{impart}
 \sgn(\im a_j^\ell)=\sgn(\ell_j).
\end{equation}
In particular, for $V=V_{(-1,-1),0}$ and the point $P$ of
Theorem~\ref{main} we have $V(P)=\Phi_{(-1,-1)}(Z_{(-1,-1)})$ and
\begin{equation}\label{near}
\begin{aligned}
 0&\le\frac{\Vol(E(W))}{2\pi}-\re V(P)\\
  &\le\pi\left(\frac1{D_1}+\frac1{D_2}\right)
        \left(1+\frac{0.118}{2(1-0.118)}\right)<0.0427 .
\end{aligned}
\end{equation}
\end{proposition}
\begin{proof}
Write $a=(a_1,a_2)$ and denote the function $s$ in
Lemma~\ref{smallcritical} by $s(a)$. For $|a_1|,|a_2|\le0.088$ and
$|s|\le0.0241$, the real projection lies in the interior of $Q$,
since $0.176<\theta_{2,*}<0.177$ and
$0.176-0.0241-0.088>0.034$. We have
\[
 \partial_s\Phi_\ell(a,s)=(s-s(a))
 \int_0^1\partial_s^2\Phi_\ell\big(a,s(a)+t(s-s(a))\big)\,\dd t.
\]
The integral has real part at most $-\nu$ by Lemma~\ref{hessian}.
Thus $\partial_s\Phi_\ell=0$ is equivalent to $s=s(a)$. On this
graph the other two equations become
\[
 \partial_{a_j}\Phi_\ell(a,s(a))
 =\frac{\pi\sqrt{-1}}{q_j}
 \big[(p_j+2\sqrt{-1}\,q_j f_j(a))a_j+\ell_j\big]=0 .
\]
Since $2q_j\le\sqrt{D_j}$, we have
\begin{align*}
 |p_j+2\sqrt{-1}\,q_j f_j|
 &\ge |p_j+(2+2\sqrt{-1})q_j|-2q_j|f_j-c_0|\\
 &>\sqrt{D_j}-0.236q_j\ge0.882\sqrt{D_j}.
\end{align*}
If $D_j<169$, then $q_j\le6$. For $q_j=6$ we would have
$13\le(p_j+12)^2<25$, hence $|p_j+12|=4$, contrary to
$\gcd(p_j,6)=1$. For $q_j=5$ we have $(p_j+10)^2\ge57$,
so $|p_j+10|\ge8$ and $D_j\ge164$. Considering $D_j\ge169$ first
and then $D_j<169$ with $q_j\le4$ or $q_j=5$, we obtain
\[
 \sqrt{D_j}-0.236q_j
 \ge \min\{0.882\cdot13,\sqrt{157}-0.236\cdot4,\sqrt{164}-0.236\cdot5\}
 >\frac{1}{0.088}.
\]
Set $\rho_1=\rho_2=0.088$, $\rho_3=0.0241$. Define
\begin{equation}\label{pm-map}
 T_j(a)=-\frac{\ell_j}{p_j+2\sqrt{-1}\,q_j f_j(a)}
 \quad(j=1,2),\qquad T_3(a)=s(a).
\end{equation}
The functions in \eqref{pm-map} depend only on $a$.
Lemma~\ref{smallcritical} and the preceding bounds give
$|T_k(a)|<\rho_k$ for $k=1,2,3$ on the closed bidisc.
For $j=1,2$ let
$\Pi_j(z)=z/\max(1,|z|/\rho_j)$. On the box
\[
 \prod_{k=1}^3
 \{z_k\in\C:|\re z_k|\le\rho_k,\ |\im z_k|\le\rho_k\}
 \ \subset\ \C^3\simeq\mathbb R^6
\]
consider the three complex functions
\[
 F_k(z)=z_k-T_k\big(\Pi_1(z_1),\Pi_2(z_2)\big),\qquad k=1,2,3.
\]
For each $k$ and $b=\re,\im$ the two face inequalities are
\begin{equation}\label{pm-signs}
 \begin{aligned}
 b F_k(z)&\le-\rho_k+|T_k|<0 &&\text{if } b z_k=-\rho_k,\\
 b F_k(z)&\ge \rho_k-|T_k|>0 &&\text{if } b z_k=\rho_k.
 \end{aligned}
\end{equation}
By \eqref{pm-signs} and the Poincar\'e--Miranda theorem, the six real components have
a common zero. At that zero $|z_k|=|T_k|<\rho_k$, so
$\Pi_j(z_j)=z_j$ for $j=1,2$. Hence $a=(z_1,z_2)$, $s=z_3$
solve all three equations in \eqref{doublecrit} for $m=0$.
Moreover,
\[
 \im a_j=\frac{2q_j\ell_j\re f_j}{|p_j+2\sqrt{-1}\,q_j f_j|^2},
 \qquad \re f_j>1-0.118>0 .
\]
This proves \eqref{impart}. For any two points $Z,W$ in the convex
region of Lemma~\ref{hessian}, complex symmetry gives
\begin{align*}
 &-\re\big((Z-W)^*(\nabla\Phi_\ell(Z)-\nabla\Phi_\ell(W))\big)\\
 &\quad=-\int_0^1\re\big((Z-W)^*
      \Phi_\ell''(W+t(Z-W))(Z-W)\big)\,\dd t
       \ge\nu |Z-W|^2 .
\end{align*}
Thus the critical point is unique there. The Hessian is invertible
by the same estimate, so the implicit function theorem gives real
analytic dependence on $\ell$.

Take $\ell=(-\tau,-\tau)$, $0\le\tau\le1$.
The bound just proved gives $|a_j^\ell|\le0.088\tau$.
The functions $f_j-c_0$ vanish to second order, so applying Schwarz's
lemma on the complex radial line gives $|f_j-c_0|\le0.118\tau^2$.
Subtracting the value obtained by replacing $f_j$ by $c_0$ gives
\[
 \left|a_j^\ell-\frac{\tau}{p_j+(2+2\sqrt{-1})q_j}\right|
 \le \frac{2q_j\tau}{D_j}\frac{0.118\tau^2}{1-0.118}.
\]
Since $\nabla\Phi_\ell(Z_\ell)=0$, we obtain
\begin{align*}
 \frac{\dd}{\dd\tau}\re\Phi_\ell(Z_\ell)
   &=\pi\sum_{j=1}^2\frac{\im a_j^\ell}{q_j}\le0,\\
 -\frac{\im a_j^\ell}{q_j}
   &\le\frac{2\tau}{D_j}
       +\frac{2\tau^3}{D_j}\frac{0.118}{1-0.118}.
\end{align*}
Integrating from $0$ to $1$ and using \eqref{Bzero} gives
\eqref{near}. Reflection of the colors gives the same critical
value for all four sign choices.
\end{proof}

\subsection{Fourier coefficients that can be neglected}\label{other-modes}
We first treat the internal frequency as in
\cite[Proposition 6.5]{CZ}. Recall that $m=0$ corresponds to
$m_2=1$ there.

\begin{figure}[tb]
\centering
\begin{tikzpicture}[x=1cm,y=1cm,>=Stealth,font=\small]
 \fill[ink!4] (0,0) rectangle (6.05,1.24);
 \draw[ink,thick,->] (0,0)--(3.15,0);
 \draw[ink,thick] (3.13,0)--(6.05,0);
 \draw[gray,thin] (0,-1.24)--(0,1.24) (6.05,-1.24)--(6.05,1.24);
 \draw[ink,thick,->] (0,1.24)--(3.15,1.24);
 \draw[ink,thick] (3.13,1.24)--(6.05,1.24);
 \draw[rust,thick,->] (0,-1.24)--(3.15,-1.24);
 \draw[rust,thick] (3.13,-1.24)--(6.05,-1.24);
 \fill[ink] (2.09,1.24) circle(1.7pt) node[above=2pt] {$u_*$};
 \draw[densely dotted] (2.09,0)--(2.09,1.22);
 \node[below] at (2.09,0) {$\theta_{2,*}$};
 \node[left] at (0,0) {$l$}; \node[right] at (6.05,0) {$u$};
 \node[left] at (0,1.24) {$+\sqrt{-1} h$};
 \node[left] at (0,-1.24) {$-\sqrt{-1} h$};
 \node[anchor=west,ink] at (6.32,1.24) {$m\le0$};
 \node[anchor=west,rust] at (6.32,-1.24) {$m\ge1$};
 \draw[->,thin,gray] (8.55,0)--(12.25,0) node[right] {$\theta_1$};
 \draw[->,thin,gray] (10.4,-.25)--(10.4,1.66) node[above] {$\theta_2$};
 \draw[ink,thick] (10.4,.00)--(8.90,1.40)--(11.90,1.40)--cycle;
 \filldraw[fill=rust!20,draw=rust] (10.226,.258)--(10.574,.258)--(11.096,.745)--(9.704,.745)--cycle;
 \draw[rust,thin] (10.71,.4)--(11.62,-.53) node[right] {$Q$};
 \node[anchor=east] at (8.92,1.43) {$\frac12$};
 \node at (10.4,-.87) {$x=0$};
\end{tikzpicture}
\caption{The internal contour (left), shown for $\theta_1=x=0$ with saddle $u_*$.
In general $l=\max(|\theta_1|,|x|)+\eps$ and $u=1/2-\eps$.
The section $x=0$ of the real domain (right) shows the projection of
the retained polytope on the upper face.}
\label{contour}
\end{figure}
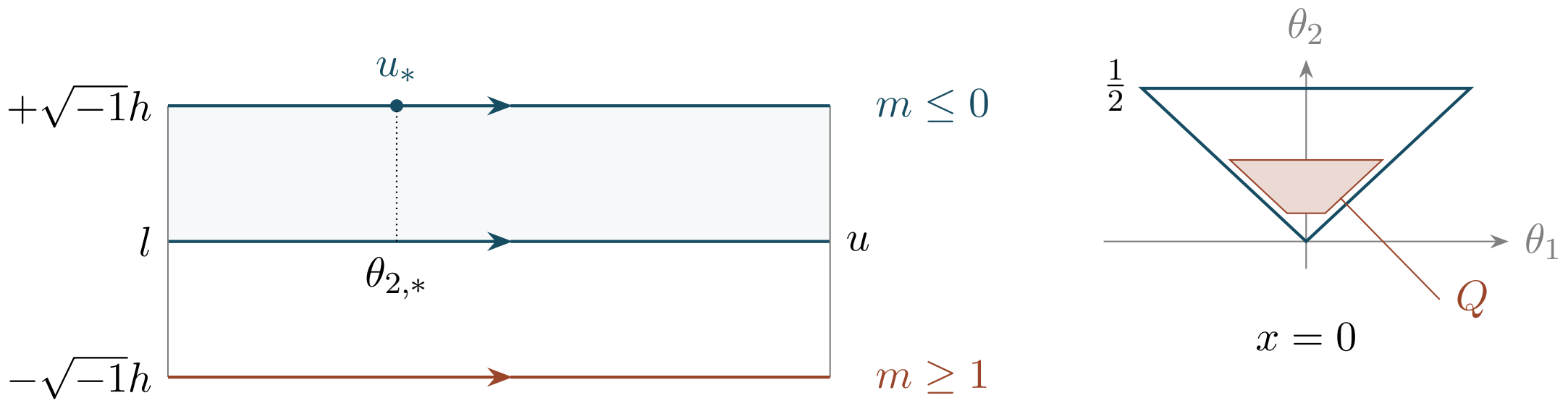

\begin{proposition}\label{internal-modes}
For every pair of odd integers $\ell$ and every $m\ne0$,
\[
 |I_{\ell,m}|\le C\exp\left\{(N+\tfrac12)
              \left(\frac{\Vol(E(W))}{2\pi}-0.0431\right)\right\}.
\]
For $m=0$, up to an error of the same order, $I_{\ell,0}$ is
\[
 \int_Q A_N(\theta_1,x,u_*+s)
  \prod_{j=1}^2\sin\frac{\pi(a_j-d_j\ell_j)}{q_j}\,
  e^{(N+\frac12)\Phi_\ell(\theta_1,x,s)}
  \,\dd\theta_1\,\dd x\,\dd s ,
\]
where $Q$ is in the shifted coordinates of Section~\ref{saddle}.
The constants are independent of $\ell,m$.
\end{proposition}
\begin{proof}
For each coefficient in \eqref{I}, replace $\chi$ by the indicator
of $\cD_\eps$. The difference is supported in the boundary layer
of Section~\ref{poissonsec}, where the real part of the phase is at
most $\Vol(E(W))/(2\pi)-0.0431$. Keeping $\theta_1,x$ real, translate the interval
\[
 \max(|\theta_1|,|x|)+\eps\le\theta_2\le1/2-\eps
\]
by $\sqrt{-1}h$ for $m\le0$ and by $-\sqrt{-1}h$ for $m\ge1$,
as in Figure~\ref{contour}. The amplitude is holomorphic and
uniformly bounded on the compact set swept out by the translation.
The vertical sides satisfy the same boundary estimate. On the two
horizontal segments, \eqref{up} and \eqref{down} give
\[
 \re V_{\ell,m}\le
 \begin{cases}
 \Vol(E(W))/(2\pi)-2\pi h|m|,&m\le-1,\\
 6\Li_2(1/\sqrt5)/(2\pi)-2\pi h(m-1),&m\ge1 .
 \end{cases}
\]
For $m=0$ we discard the complement of $Q$ on the upper face by
Proposition~\ref{height}(2), then put $\theta_2=u_*+s$.
The sines have real arguments during this deformation. This gives
the stated uniform bounds.
\end{proof}

\subsection{The case of zero internal frequency}\label{sum}
Following Wong and Yang \cite[Section 6.1, Figure 5]{WY} and
\cite[(6.41)--(6.42)]{CZ}, we deform the integration domain so that
its central part is horizontal and passes through a critical point.
For an arbitrary pair of odd indices put
\begin{equation}\label{clipping}
 \ell'_j=\sgn(\ell_j),\qquad Y=\im Z_{\ell'} .
\end{equation}
Write $X=(\theta_1,x,s)$ for a real point of $Q$.
For any $X\in Q$ the difference of the phases is linear in
the two colors. Hence
\[
 \re(\Phi_\ell-\Phi_{\ell'})(X+\sqrt{-1}Y)
   =-\pi\sum_{j=1}^2\frac{(\ell_j-\ell'_j)Y_j}{q_j}
   =-\pi\sum_{j=1}^2\frac{(|\ell_j|-1)|Y_j|}{q_j}
\]
by \eqref{impart} and \eqref{clipping}. Integrating the Hessian estimate along the
segment from $\re Z_{\ell'}$ to $X$ at height $Y$ gives
\begin{equation}\label{top}
 \re\Phi_\ell(X+\sqrt{-1} Y)\le \re V(P)
 -\frac{\nu}{2}|X-\re Z_{\ell'}|^2
 -\pi\sum_{j=1}^2\frac{(|\ell_j|-1)|Y_j|}{q_j} .
\end{equation}

\proofheading{Deformation of the contour.}
The origin is an interior point of $Q$ in the shifted coordinates.
Put $Q_\delta=(1-\delta)Q$ with $0<\delta<1$. Choose $\delta$ small
enough that all four $\re Z_{\ell'}$ are in the interior of $Q_\delta$.
On $\partial Q$, Proposition~\ref{height}(2) gives
$\re\Phi_\ell(X)\le \Vol(E(W))/(2\pi)-0.0435$. For real $X$ this real part is
independent of $\ell$. By compactness, decreasing $\delta$ if
necessary, we have
\begin{equation}\label{base-gap}
 \begin{aligned}
 \re\Phi_\ell(X)&\le\frac{\Vol(E(W))}{2\pi}-0.0431\\
 &<\re V(P)-0.0004,\qquad X\in Q\setminus\operatorname{int}Q_\delta,
 \end{aligned}
\end{equation}
where the strict inequality follows from \eqref{near}.
Deform only $Q_\delta$ by the homotopy $X\mapsto X+\sqrt{-1}\,tY$,
$0\le t\le1$. The resulting chain consists of
\begin{equation}\label{flat-top-contour}
 \begin{aligned}
 \Gamma_{\rm top}&=\{X+\sqrt{-1}Y:X\in Q_\delta\},\\
 \Gamma_{\rm side}&=\{X+\sqrt{-1}tY:X\in\partial Q_\delta,\ 0\le t\le1\},\\
 \Gamma_{\rm base}&=Q\setminus\operatorname{int}Q_\delta .
 \end{aligned}
\end{equation}
Orient the pieces so that the common boundaries cancel and the
outer boundary is $\partial Q$. All the arguments of the
dilogarithms stay in their strips throughout the homotopy.
By \eqref{amp} the integrand in Proposition~\ref{internal-modes}
is a holomorphic three-form there for large $N$. Stokes' theorem
therefore gives the integral over the three pieces of
\eqref{flat-top-contour}.

\proofheading{Estimates on the three pieces.}
On $\Gamma_{\rm top}$, if $\ell\ne\ell'$ then $|\ell_j|\ge3$ for
some $j$. By \eqref{top} the loss is at least
$2\pi\min_{j=1,2}(|Y_j|/q_j)>0$, with a positive minimum over the
four choices of $\ell'$ for fixed slopes.
On $\Gamma_{\rm base}$ we have \eqref{base-gap}. Finally put
\[
 d_0=\min_{\ell'\in\{\pm1\}^2}
       \operatorname{dist}(\re Z_{\ell'},\partial Q_\delta)>0.
\]
For $X\in\partial Q_\delta$, Lemma~\ref{hessian} gives
\[
 \frac{\dd^2}{\dd t^2}\re\Phi_\ell(X+\sqrt{-1}tY)
 =-\re\Phi_\ell''(X+\sqrt{-1}tY)[Y,Y]\ge\nu|Y|^2 .
\]
Thus the maximum on each segment occurs at an endpoint. By
\eqref{base-gap} at $t=0$ and \eqref{top} at $t=1$ we get
\[
 \sup_{\Gamma_{\rm side}}\re\Phi_\ell
     \le\re V(P)-\min\{0.0004,\nu d_0^2/2\}.
\]
The two sines are uniformly bounded on the chain since their
index-dependent shifts are real. The other factor $A_N$ is
uniformly bounded by \eqref{amp} and Lemma~\ref{interp}.

\proofheading{Summation of the error terms.}
Call $(\ell,m)$ leading if $m=0$ and $|\ell_1|=|\ell_2|=1$.
For fixed slopes satisfying \eqref{length}, Proposition~\ref{internal-modes},
\eqref{near} and the preceding estimates give some $\eta>0$ such that
\begin{equation}\label{bound1}
 |I_{\ell,m}|\le C e^{(N+\frac12)(\re V(P)-\eta)}
 \qquad\text{for every nonleading mode}.
\end{equation}
This pointwise bound alone does not control the infinite sum.
Return to the smooth integral \eqref{I} and extract the exponential
with linear frequency vector $(\ell_1/(2q_1),\ell_2/(2q_2),-m)$ in units
of $2\pi(N+\frac12)$. Integrating by parts $k$ times in the coordinate with the
largest absolute frequency yields
\begin{equation}\label{bound2}
 |I_{\ell,m}|\le C_k e^{(N+\frac12)C_0}(1+|\ell_1|+|\ell_2|+|m|)^{-k}.
\end{equation}
There are no boundary terms, since $\chi$ has compact support in
$\cD$. For each $j$ and $s\ge0$,
\[
 \left|\partial_{a_j}^s\sin\frac{\pi(a_j-d_j\ell_j)}{q_j}\right|
 \le(\pi/q_j)^s\qquad(a_j\in\mathbb{R}).
\]
Lemma~\ref{interp} and \eqref{amp} bound the derivatives of $A_N$
uniformly there. The $k$ differentiations of the exponential cost at
most $C_k(N+\tfrac12)^k$, cancelled by the frequency denominators.
We can take $C_0=1+\max_{\operatorname{supp}\chi}\re G$
independently of $k$.
Combine \eqref{bound1} and \eqref{bound2} with exponents $1-\theta$ and
$\theta$, choosing $\theta>0$ so small that the rate is below
$\re V(P)-\eta/2$, then $k\theta>3$. This proves
\begin{equation}\label{summable}
 \sum_{\text{nonleading }(\ell,m)}|I_{\ell,m}|
       =O\left(e^{(N+\frac12)(\re V(P)-\eta/2)}\right).
\end{equation}

\subsection{Final proof}\label{final-proof}
We now prove Theorem~\ref{main}. By \eqref{summable} we need only
consider the four leading Fourier coefficients.
Let $\ell^*=(-1,-1)$, $V=V_{\ell^*,0}$,
$P=(a_1^{\ell^*},a_2^{\ell^*},u_*+s^{\ell^*})$ and $\mathcal H=V''(P)$.
Reflection of one color sends $\ell_j$ to $-\ell_j$ and changes the
signs of both $c_{j,\ell_j}$ and the corresponding sine in \eqref{I}.
By evenness of the cutoff and the amplitude,
\begin{equation}\label{four}
 \sum_{|\ell_1|=|\ell_2|=1}c_{1,\ell_1}c_{2,\ell_2}I_{\ell,0}
       =4c_{1,-1}c_{2,-1}I_{\ell^*,0}.
\end{equation}
Combining \eqref{four} with \eqref{poisson} and \eqref{summable}
gives the phase factor
\begin{equation}\label{level-phase}
 \xi_r=\frac{e^{\pi\sqrt{-1}\left(\frac{N+\frac12}{3}-\frac1{N+\frac12}\right)}}{\sqrt{-1}}
          \prod_{j=1}^2\left(\sqrt{rq_j}\,\kappa_{j,r}C_{r,j}c_{j,-1}\right).
\end{equation}
By \eqref{kirby-phase}, \eqref{cs} and \eqref{exact-cr},
$|\kappa_{j,r}|=|c_{j,-1}|=\sqrt{rq_j}\,|C_{r,j}|=1$, so $|\xi_r|=1$.

\proofheading{The Hessian at the critical point.}
We calculate the determinant in the variables of \eqref{F}, as in
\cite[(6.53)--(6.54)]{CZ}. At $P$ put
$A_j=e^{2\pi\sqrt{-1}a_j^{\ell^*}}$ and $T=e^{2\pi\sqrt{-1}\theta_2}$.
By differentiating \eqref{doublecrit} and using
$z/(1-z)=-1-1/(z-1)$ we obtain
\begin{equation}\label{hessian-rat}
\begin{aligned}
 \frac{\mathcal H}{2\pi\sqrt{-1}}
 &=\begin{pmatrix}
 m_{11}&0&m_{13}\\
 0&m_{22}&m_{23}\\
 m_{13}&m_{23}&m_{33}
 \end{pmatrix},\\
 m_{jj}&=\frac{p_j}{2q_j}-1-\frac{1}{TA_j-1}
                           -\frac{1}{T/A_j-1},\\
 m_{j3}&=\frac{1}{T/A_j-1}-\frac{1}{TA_j-1},\qquad j=1,2,\\
 m_{33}&=-\frac{1}{T-1}+\frac{4}{T^2-1}
          -\sum_{j=1}^2\left(\frac{1}{TA_j-1}
                              +\frac{1}{T/A_j-1}\right).
\end{aligned}
\end{equation}
In the last entry the constant terms cancel since $1-5+4=0$.
In particular, at $A_1=A_2=1$, $T=T_*$ the Hessian of $G$ is
\[
 G''(P_*)=\pi\diag\big(-2+2\sqrt{-1},-2+2\sqrt{-1},-4+3\sqrt{-1}\big).
\]
Expanding the determinant in \eqref{hessian-rat} gives
\begin{equation}\label{det-hessian-rat}
 \det(-\mathcal H)=8\pi^3\sqrt{-1}\,
 (m_{11}m_{22}m_{33}-m_{22}m_{13}^2-m_{11}m_{23}^2).
\end{equation}

\proofheading{Expansion of the amplitude.}
Put $w/\sinh w=\sum_{n\ge0}\alpha_{2n}w^{2n}$ near $w=0$.
On compact substrips, for each $d\ge0$ the integral \eqref{integral}
gives, with every fixed number of derivatives,
\begin{equation}\label{lambda-exp}
 \lambda_N(z)=\sum_{n=0}^{d}
          \frac{\alpha_{2n}\lambda^{(2n)}(z)}{(2N+1)^{2n}}
            +O\big((N+\tfrac12)^{-2d-2}\big).
\end{equation}
Indeed, for $w=x/(N+\tfrac12)$ and $x\ge0$,
\[
 \frac{w}{\sinh w}=\sum_{n=0}^d\alpha_{2n}w^{2n}
                 +O_d(w^{2d+2}).
\]
Taylor's theorem gives the bound for $0\le w\le1$ and polynomial
growth gives it for $w\ge1$. The quotient
$\sinh((2z-1)x)/\sinh x$ decays exponentially as $x\to\infty$
on compact substrips. Each derivative in $z$ introduces a factor
$2x$, and the same dominated estimate applies to the differentiated
remainders. As $\alpha_2=-1/6$, shifting the argument gives
\begin{equation}\label{U-exp}
\begin{aligned}
 &(N+\tfrac12)\left[\lambda_N\left(z+\tfrac1r\right)-\lambda(z)\right]\\
 &\quad=\frac12\lambda'(z)+
     \left(\frac18-\frac1{24}\right)\frac{\lambda''(z)}{N+\frac12}
       +O\big((N+\tfrac12)^{-2}\big).
\end{aligned}
\end{equation}
For every order the same Taylor expansion is uniform with derivatives.
Insert it in \eqref{amp}, expand the exponential, and write
$Z=(\theta_1,x,\theta_2)$. We obtain
\begin{equation}\label{A-exp}
\begin{aligned}
 A_N(Z)\prod_{j=1}^2\sin\frac{\pi(a_j+d_j)}{q_j}
   &\sim\sum_{n\ge0}\frac{\mathscr A_n(Z)}{(N+\frac12)^n},\\
 \mathscr A_0(Z)&=A_\infty(Z)\prod_{j=1}^2\sin\frac{\pi(a_j+d_j)}{q_j},\\
 \mathscr A_1(Z)&=\frac{\mathscr A_0(Z)}{12}
          \left(\sum_{z\in\cA}\lambda''(z)-\lambda''(2\theta_2)\right).
\end{aligned}
\end{equation}
For a fixed truncation at $n=d$ the exponential of the discarded
part of $\log A_N$ is $1+O((N+\frac12)^{-d-1})$, with the same
property after any fixed number of differentiations of the error.

\proofheading{Saddle point expansion.}
On $\Gamma_{\rm top}$ in \eqref{flat-top-contour}, return to the
original coordinates and put $Z=P+v/\sqrt{N+\frac12}$.
With $V_k[v]=V^{(k)}(P)[v^k]/k!$, Taylor's formula gives
\[
 (N+\tfrac12)(V(Z)-V(P))=
 \tfrac12 v^T\mathcal H v+
 \sum_{k\ge3}(N+\tfrac12)^{1-k/2}V_k[v].
\]
For a polynomial $P_0$ put
\[
 \langle P_0\rangle_{\mathcal H}
 = \frac{\sqrt{\det(-\mathcal H)}}{(2\pi)^{3/2}}
      \int_{\mathbb{R}^3}P_0(v)e^{v^T\mathcal H v/2}\,\dd v.
\]
Here $\sqrt{\det(-\mathcal H)}$ is continued from the positive
square root on real positive definite matrices. Indeed, the domain of
complex symmetric matrices $B$ with $\re B>0$ is convex. For $w\ne0$
we have $\re(w^*Bw)=w^*(\re B)w>0$, so $\det B$ has no zero on
this domain. Lemma~\ref{hessian} places $-\mathcal H$ in it and
the continuation along the segment from the identity is unique.
Analytic continuation of the real Gaussian integral on this domain
gives $\langle 1\rangle_{\mathcal H}=1$.

By \eqref{top} the contribution of $|v|>\log N$ is smaller than
every power of $N^{-1}$ after factoring out $e^{(N+\frac12)V(P)}$.
For $|v|\le\log N$ the sum of the cubic and higher terms in the
exponent is $O(N^{-1/2}|v|^3)$. Since
$N^{-1/2}(\log N)^3\to0$, its exponential is uniformly bounded
on this ball. Expanding the exponential and the amplitudes
through degree $2d+1$ in $(N+\frac12)^{-1/2}$ gives a remainder
bounded by $C_d N^{-d-1}(1+|v|)^{m_d}$ times the absolute value of
the Gaussian. This is integrable since $-\re\mathcal H>0$.
The coefficient of degree $k$ has parity $(-1)^k$ in $v$, so all
odd moments vanish. It follows that
\[
 \begin{aligned}
 I_{\ell^*,0}
 &=\left(\frac{2\pi}{N+\frac12}\right)^{3/2}
       \frac{e^{(N+\frac12)V(P)}}{\sqrt{\det(-\mathcal H)}}\\
 &\quad\cdot\left(\sum_{n=0}^d
     \frac{\langle Q_{2n}\rangle_{\mathcal H}}{(N+\frac12)^n}
              +O\big((N+\tfrac12)^{-d-1}\big)\right),
 \end{aligned}
\]
where, using $h$ only as a formal variable for coefficient extraction,
\[
 Q_{2n}(v)=[h^{2n}]\,
     \exp\left(\sum_{k\ge3}h^{k-2}V_k[v]\right)
     \sum_{m\ge0}h^{2m}\mathscr A_m(P+hv).
\]
For example,
\begin{align*}
 Q_0&=\mathscr A_0(P),\\
 Q_2&=\mathscr A_1(P)+\tfrac12 \mathscr A_0''(P)[v^2]+\mathscr A_0'(P)[v]V_3[v]\\
    &\qquad+\mathscr A_0(P)\left(V_4[v]+\tfrac12 V_3[v]^2\right).
\end{align*}
The common factor in \eqref{poisson} and \eqref{four}, after
extracting $\xi_r$ and multiplying by the Gaussian scale, is
\[
 \frac{2(N+\frac12)^3}{\sqrt r}\cdot4
 \cdot\frac1{r\sqrt{q_1q_2}}
 \left(\frac{2\pi}{N+\frac12}\right)^{3/2}
   =\frac{8\pi^{3/2}}{\sqrt{q_1q_2}},
\]
since $N+\frac12=r/2$.

\proofheading{Evaluation of the leading coefficient.}
For $0<\re z<1$ we have
\[
 \log(2\sin\pi z)=\pi\sqrt{-1}(1/2-z)
                       +\log(1-e^{2\pi\sqrt{-1}z}).
\]
At $P$, equation \eqref{doublecrit} with $m=0$ gives
\[
 \sum_{z\in\cA}\log(1-e^{2\pi\sqrt{-1}z})
    =\pi\sqrt{-1}(2\theta_2-1)+2\log(1-T^2).
\]
Since $\sum_{z\in\cA}z=5\theta_2$, substitution in \eqref{ampinf}
as in \cite[(6.51)--(6.52)]{CZ} yields
\begin{align*}
 \log A_\infty(P)
 &=-\frac{\pi\sqrt{-1}\theta_2}{2}
    -\frac12\big[\pi\sqrt{-1}(1-\theta_2)+\log(1-T^2)\big]\\
 &=-\frac{\pi\sqrt{-1}}2-\frac12\log(1-T^2).
\end{align*}
Here $|T|<1$ by \eqref{geobox}, so $\sqrt{1-T^2}$ takes the value
one at $T=0$ and is holomorphic on the unit disk. Therefore
\[
 Q_0=\mathscr A_0(P)
 =\frac{-\sqrt{-1}}{\sqrt{1-T^2}}
      \prod_{j=1}^2\sin\frac{\pi(a_j^{\ell^*}+d_j)}{q_j}\ne0.
\]
Indeed $\im a_j^{\ell^*}<0$ by \eqref{impart} and $d_j$ is real.
Using $(N+\tfrac12)^{-1}=(4\pi\sqrt{-1}/r)/(2\pi\sqrt{-1})$
we obtain \eqref{main-exp}, with
\begin{equation}\label{constant}
 \omega=\frac{8\pi^{3/2}Q_0}
             {\sqrt{q_1q_2}\,\sqrt{\det(-\mathcal H)}},\qquad
 \kappa_n=\frac{\langle Q_{2n}\rangle_{\mathcal H}}
                 {Q_0(2\pi\sqrt{-1})^n}\quad(n\ge1).
\end{equation}
The errors in \eqref{poisson} and \eqref{summable} are exponentially
smaller by \eqref{near}. Using $|\xi_r|=1$ and \eqref{filled} gives
\[
 \frac{4\pi}{r}\log|\RT_r(M)|
 =2\pi\re V(P)+O(r^{-1})=\Vol(M)+O(r^{-1}).
\]
The second limit follows from \eqref{Z}. This proves Theorem~\ref{main}.

\end{document}